\documentclass[11pt,a4paper]{article}
\usepackage[T1]{fontenc}
\usepackage[utf8]{inputenc}
\usepackage{lmodern,amsmath,amssymb,amsthm,microtype,tikz}
\usepackage[margin=26mm]{geometry}
\usepackage{longtable}
\usepackage{xurl}
\usepackage[hidelinks,bookmarks=false]{hyperref}
\usepackage{sectsty}
\allsectionsfont{\boldmath}
\newtheorem{theorem}{Theorem}
\newtheorem{lemma}[theorem]{Lemma}
\newtheorem{corollary}[theorem]{Corollary}

\theoremstyle{plain}
\newtheorem{conjecture}[theorem]{Conjecture}
\newtheorem*{abstractsize}{Conjecture~\ref{size}}
\newtheorem*{abstractstructure}{Conjecture~\ref{structure}}
\newcommand{\Dy}{\mathcal D}
\newcommand{\ddn}{\mathbf{d}}
\newcommand{\ind}{\mathbf{1}}
\newcommand{\Rfam}{\mathcal R}
\newcommand{\Bfam}{\mathcal B}
\newcommand{\Maj}{\mathcal M}
\newcommand{\Sel}{\mathcal Q}
\newcommand{\up}{\mathbf{u}}
\title{A Unified Perspective on the Erd\H{o}s--Ko--Rado and Kneser--Lov\'asz Theorems}
\author{Reza Naserasr\\
{\small CNRS, Universit\'e Paris Cit\'e}\\
{\small Paris, France}\\[-2pt]
{\small\href{mailto:reza@irif.fr}{\texttt{reza@irif.fr}}}
\and
Lujia Wang\\
{\small Hainan Bielefeld University}\\
{\small of Applied Sciences, Danzhou, China}\\[-2pt]
{\small\href{mailto:lujia.wang@hibiuh.edu.cn}{\texttt{lujia.wang@hibiuh.edu.cn}}}}
\date{\vspace{-23pt}}
\begin{document}
\maketitle

\begin{abstract}
For a graph \(G\) and a positive integer \(j\), we denote by \(\alpha_j(G)\)
the maximum order of a \(j\)-colorable induced subgraph of \(G\).
For the Kneser graph \(K(n,k)\), a question of Erd\H{o}s and Hajnal
amounts to determining \(\alpha_j(K(n,k))\).
For \(n\ge 2k\), by the Erd\H{o}s--Ko--Rado theorem and
the theorem of Lov\'asz, respectively, we have
$\alpha_1(K(n,k))=\binom{n-1}{k-1}$ and $\alpha_{n-2k+1}(K(n,k))\le\binom nk-1$.
For \(k\ge3\) and \(n\ge2k+1\), we obtain the stronger bound
\(\alpha_{n-2k+1}(K(n,k))\le\binom nk-2k\) by applying
Lov\'asz's connectivity theorem to the neighborhood complex
after vertex deletions. This is the best bound obtainable
by this method.

For nonnegative weights on the points of \([n]\) with
sum \(1\), the \(k\)-sets of weight greater than \(1/2\) form a
\emph{strict weighted majority}. The \(k\)-sets of weight \(1/2\)
are the \emph{ties}.

For \(n\ge2k\) and \(1\le j\le n-2k+2\), we propose
the following two conjectures.

\begin{abstractsize}
\(\alpha_j(K(n,k))\) equals the maximum size of a
union of \(j\) strict weighted majorities.
\end{abstractsize}

\begin{abstractstructure}
Every maximum \(j\)-colorable family in \(K(n,k)\)
is the union of \(j-1\) strict weighted majorities and an
intersecting family of \(k\)-sets, each of weight at least
\(1/2\) for the same nonnegative weight vector of total weight \(1\).
\end{abstractstructure}

For the odd graph \(K(2k+1,k)\), we prove both
conjectures for \(j=2\). For nonnegative integers \(a,b\)
satisfying \(a+b=k-1\) and \(a\le b\le a+1\), the
maximum order of an induced bipartite subgraph is
\[
 \alpha_2(K(2k+1,k))
 =\binom{2k+1}{k}-\binom{2a+1}{a}\binom{2b+1}{b}.
\]
The union of the strict majorities on two disjoint
sets of sizes \(2a+1\) and \(2b+1\) achieves this maximum.
For \(k\ge4\), the distinction between Conjectures~\ref{size} and~\ref{structure} is necessary even for odd graphs.

For any positive weights \(\lambda,\mu\), we also characterize
all ordered pairs \((R,B)\) of disjoint independent sets in
\(K(2k+1,k)\) that maximize \(\lambda|R|+\mu|B|\).

We also show that deleting any vertex of the odd graph
strictly decreases the minimum total weight of a fractional cover
of its vertices by induced bipartite subgraphs.

We conclude with a report on further results concerning our conjectures.
\end{abstract}

\section{Two questions on induced subgraphs of Kneser graphs}

For a graph $G$ and a positive integer $j$, we denote by $\alpha_j(G)$
the maximum number of vertices of $G$ which can be colored with $j$
colors. Thus
$\alpha_j(G)=\max\{|X|:X\subseteq V(G),\ \chi(G[X])\le j\}$.
In particular, $\alpha_1(G)$ is the independence number of $G$,
$\alpha_2(G)$ is the maximum order of an induced bipartite subgraph
of $G$, and the least integer $j$ for which $\alpha_j(G)=|V(G)|$
is the chromatic number of $G$.

For a positive integer $n$, let $[n]=\{1,\ldots,n\}$.
For a finite set $X$ and a nonnegative integer $k$, we denote the
family of all $k$-subsets of $X$ by $\binom Xk$. For positive
integers $n,k$ with $n\ge 2k$, the Kneser graph $K(n,k)$ has
vertex set $\binom{[n]}k$. Two vertices are adjacent
if the corresponding sets are disjoint. A family of $k$-sets is
therefore an independent set in $K(n,k)$ if and only if it is
intersecting, that is, $S\cap T\ne\varnothing$ for every pair
of distinct members $S,T$ of the family. The common element may
depend on the pair.

Erd\H{o}s and Hajnal asked how large the union of $j$ intersecting
families of $k$-subsets of $[n]$ can be
\cite[p.~424]{E73}\cite[p.~8]{E77}. Each such union induces a
$j$-colorable subgraph of $K(n,k)$. Indeed, we can index the families
by $1,\ldots,j$ and assign to each set the least index of a family
containing it.
Conversely, the color classes of a proper coloring of an induced
subgraph are intersecting families. Thus their question is precisely
that of determining $\alpha_j(K(n,k))$.

Our second question is which families attain this
maximum. We call a family $\mathcal F\subseteq\binom{[n]}k$ a
\emph{maximum $j$-colorable family} if $|\mathcal F|=\alpha_j(K(n,k))$
and $\mathcal F$ induces a $j$-colorable subgraph of $K(n,k)$.

A permutation of $[n]$ preserves disjointness and hence induces an
automorphism of $K(n,k)$. We regard two families of $k$-sets as
\emph{equivalent} if a permutation of $[n]$ maps one onto the other.
For $n>2k$, every automorphism of $K(n,k)$ is induced by a unique
permutation of $[n]$~\cite[Corollary~7.8.2]{GR}. Thus in this range
two families are equivalent precisely when an automorphism of the
Kneser graph maps one onto the other.

For $n=2k$ and $k\ge2$, the distinction matters. The edges of
$K(2k,k)$ form a perfect matching, so an automorphism can exchange
the ends of any of its edges independently. In particular, all
maximum independent sets are equivalent under graph automorphisms.
Yet the family of all $k$-sets containing a fixed point and the
family of all $k$-sets avoiding that point are inequivalent under
permutations of $[2k]$. Both contain one member of each complementary
pair, but only the first has a point common to all its members.

\subsection{The weight of a set}

We identify a subset $S$ of $[n]$ with its characteristic vector
$\ind_S$ in $\{0,1\}^n$. For each $i\in[n]$, the $i$th coordinate
records membership in $S$. It is $1$ if $i\in S$ and $0$ otherwise.
For two subsets $S,T$ of $[n]$, the usual inner product gives
$\langle\ind_S,\ind_T\rangle=|S\cap T|$ and $\langle\ind_S,\ind_S\rangle=|S|$.
Thus the vertices of $K(n,k)$ are the $0$--$1$ vectors with exactly
$k$ coordinates equal to $1$, and adjacency is orthogonality.

A \emph{weight vector} on $[n]$ is a nonzero vector
$w=(w_1,\ldots,w_n)$ with nonnegative real coordinates. For every
$S\subseteq[n]$, the \emph{$w$-weight of $S$} is
$w(S)=\langle w,\ind_S\rangle=\sum\limits_{i\in S}w_i$.
We say that $S$ has a \emph{strict majority} of the
weight if $w(S)>w([n]-S)$, or equivalently if
$w(S)>\tfrac12 w([n])$.
We denote the families of $k$-sets for which we have a strict
majority and a tie, respectively, by
\begin{align*}
 \Maj(w)&=\{S\in\tbinom{[n]}k:w(S) > \tfrac12 w([n])\},\\
 \mathcal T(w)&=\{S\in\tbinom{[n]}k:w(S) = \tfrac12 w([n])\}.
\end{align*}
Multiplication of $w$ by a positive constant changes neither family.
We will sometimes use weights of total sum $1$. For the examples it
will be convenient to use integer weights.

If $S$ and $T$ are disjoint, then
$\ind_S+\ind_T=\ind_{S\cup T}$. Since all the coordinates of $w$
are nonnegative,
$w(S)+w(T)=\langle w,\ind_{S\cup T}\rangle\le w([n])$.
In particular, if $S\in\Maj(w)$, then every $k$-set disjoint from
$S$ has weight strictly less than $\frac{1}{2} w([n])$. This proves both
that $\Maj(w)$ is intersecting and that $S\cap T\ne\varnothing$
for every $S\in\Maj(w)$ and every $T\in\mathcal T(w)$. Consequently, if
$\mathcal H$ is an intersecting subfamily of $\mathcal T(w)$,
then $\Maj(w)\cup\mathcal H$ is intersecting.

For example, suppose that $A$ is a nonempty subset of $[n]$ and
$w=\ind_A$. Then the $w$-weight of $S$ is $|S\cap A|$. We refer to $\Maj(\ind_A)$
as the \emph{majority on $A$}. For $A=\{x\}$ this is the
star with center $x$. For $|A|=3$ it consists of all $k$-sets
containing at least two elements of $A$. In general, when $|A|$ is
odd there is no tie. When $|A|$ is even a tie occurs precisely when
$S$ contains half the elements of $A$.

For each $x\in[n]$, the strict majority on $\{x\}$ is the star
consisting of all $k$-sets containing $x$. To color the union of
$j$ stars with distinct centers, we assign a different color to
each center and give each set the color of the least center it
contains. Sets of the same color share that center. Since precisely
the $\binom{n-j}k$ sets avoiding all the centers remain uncolored,
we obtain
$\alpha_j(K(n,k))\ge \binom nk-\binom{n-j}k$.
For fixed $k$ and $j$ and sufficiently large $n$, Erd\H{o}s
\cite{E65} proved that every family of $k$-subsets of $[n]$
with more than $\binom nk-\binom{n-j}k$ members contains $j+1$
pairwise disjoint sets. Frankl \cite{Frankl2013} proved that
this holds whenever $n\ge (2j+1)k-j$. The $j+1$ disjoint sets
form a clique in $K(n,k)$ and hence require $j+1$ distinct colors.
Thus, for $n\ge (2j+1)k-j$, no $j$-colorable family is larger
than the union of $j$ stars with distinct centers.

For $1\le t\le k$, Hajnal and Rothschild \cite{HR}
studied the maximum size of a family of $k$-subsets of $[n]$
in which among any $j+1$ members some two have at least $t$
elements in common. For fixed $k,j,t$ and
sufficiently large $n$, they proved that the maximum is attained
by the family of all $k$-sets containing at least one of $j$
fixed pairwise disjoint $t$-sets. For $t=1$, the condition
excludes $j+1$ pairwise disjoint members, and the construction
is the union of $j$ stars.

Requiring $j$-colorability can impose a stronger
restriction than excluding $j+1$ pairwise disjoint sets. For example, when $j=2$ and $2k\le n<3k$,
there are no three pairwise disjoint $k$-sets in $[n]$, so the
clique condition places no restriction on the family. Yet for
$n>2k$ the whole graph has chromatic number $n-2k+2>2$.

For $j=2$, Frankl and F\"uredi \cite{FF} proved that whenever
$n>(3+\sqrt5)k/2$, the union of two stars with distinct centers has
cardinality $\alpha_2(K(n,k))$.
They also gave examples in which two intersecting families cover
more sets than two stars. For instance, in $K(7,3)$ two stars
cover $\binom73-\binom53=25$ vertices. For each of two disjoint
triples, the family of $3$-sets containing at least two points
of that triple is intersecting and has $1+3\cdot4=13$ members.
No $3$-set can contain two points of each triple, so the two
families together cover $26$ vertices.

For each fixed $j\ge2$, Ellis and Lifshitz \cite{EL} proved
that there is a constant $C_j$ such that whenever $n\ge2k+C_j
k^{2/3}$, the union of $j$ stars with distinct centers is a maximum
$j$-colorable family.
Since $C_j$ depends on $j$, this bound gives no uniform estimate
when $j$ grows with $n$. Inozemtsev and Kupavskii \cite{IK}
proved that for every $\varepsilon>0$ there is an
$n_0(\varepsilon)$ such that whenever $n\ge n_0(\varepsilon)$ and
$n-j>(2+\varepsilon)k^2$, the union of $j$ stars with distinct
centers is a maximum $j$-colorable family.

We also study $\alpha_j(K(n,k))$ when $j$ is either
one or two less than $\chi(K(n,k))=n-2k+2$.
For $k\ge2$ we have
\begin{align*}
 \alpha_{n-2k+1}(K(n,k))&\ge\binom nk-3^{k-1}
       &&\text{for } n\ge3k-2,\\
 \alpha_{n-2k}(K(n,k))&\ge\binom nk-3^k
       &&\text{for } n\ge3k.
\end{align*}
For the second bound, Kiselev and Kupavskii \cite[\S2.1]{KK}
use $n-3k$ stars and a majority on each of $k$ disjoint triples
partitioning the remaining $3k$ points. The uncolored $k$-sets are
precisely those containing one point from each triple. There are
$3^k$ such sets. For the first bound, we use $n-3k+2$ stars and the
majorities on $k-1$ disjoint triples among the remaining $3k-2$
points. Each uncolored $k$-set contains one point from each triple
and the unique point belonging to neither a triple nor the set of
star centers. Thus $3^{k-1}$ vertices remain uncolored.

For $k\ge5$ both constructions cover more vertices than the
same number of stars with distinct centers. Indeed, with either one
or two colors fewer than the chromatic number, the stars alone
leave either $\binom{2k-1}k$ or $\binom{2k}k$ vertices uncolored,
respectively. At $k=5$ these counts are $126>81$ and $252>243$.
As $k$ increases by one, each binomial coefficient grows by
a factor of $4-2/(k+1)>3$, so both inequalities persist.

Both constructions use strict majorities on blocks of size
either one or three. By allowing the weights on the
points to vary, we seek a uniform approach to the problem for every
$1\le j\le n-2k+2$, from the independence number determined by
Erd\H{o}s, Ko and Rado to the chromatic number determined by
Lov\'asz.

\subsection{Organization of the paper}

In Section~\ref{sec-conjectures} we propose two conjectures.
The first concerns the value of $\alpha_j(K(n,k))$ and the second
concerns the structure of all maximum $j$-colorable families.
We give more explicit conjectures for $j=n-2k+1$ and for $j=2$.

These two cases coincide when $n=2k+1$. In Section~\ref{two-blocks}
we state our formula for $\alpha_2(K(2k+1,k))$. We also consider
partial two-colorings in which each red vertex has weight $\lambda$
and each blue vertex has weight $\mu$, where $\lambda,\mu\ge0$.
In Section~\ref{sec-comparison} we prove the formula and determine
the maximum total weight of the colored vertices.

In Section~\ref{odd-equality} we characterize all partial
two-colorings attaining this maximum when both weights are positive.
We conclude that section by proving both conjectures
for $j=2$ and $n=2k+1$. For every $k\ge4$ we also construct a
maximum $2$-colorable family in $K(2k+1,k)$ that cannot be
expressed as a union of fewer than four strict weighted majorities.

In Section~\ref{sec:smallest-fb} we consider fractional
covers of the vertices of a graph by induced $j$-colorable subgraphs.
For $j=2$ we show that deleting any vertex of $O_k$ strictly
decreases the minimum total weight of such a cover.
In Section~\ref{future-work} we report further results
in support of Conjectures~\ref{size} and~\ref{structure} and
describe a conditional extension of the result on fractional covers.

\par

A \hyperref[notation]{glossary of notation} appears on page~\pageref{notation}.

\section{The conjectures}\label{sec-conjectures}

Every union of $j$ strict weighted majorities is $j$-colorable,
since each majority is intersecting. Can the weights
be chosen so that the union has size $\alpha_j(K(n,k))$?

\begin{conjecture}\label{size}
For all positive integers $n,k,j$ with $n\ge 2k$ and
$1\le j\le n-2k+2$, the maximum $\alpha_j(K(n,k))$
is achieved by a union of $j$ strict weighted majorities.
That is to say,
\[
 \alpha_j(K(n,k))=
 \max\limits_{w^{(1)},\ldots,w^{(j)}}
 \left|\bigcup\limits_{i=1}^{j}\Maj(w^{(i)})\right|,
\]
where the maximum is taken over all $j$-tuples of
weight vectors on $[n]$.
\end{conjecture}

Even if verified, Conjecture~\ref{size} would not by itself
describe all the families attaining the maximum. In $K(9,4)$, two inequivalent families attain the same
maximum. In both examples let $w_1=\ind_{\{1,2,3\}}$. For either
$w_2=\ind_{\{4,5,6,7,8\}}$ or $w_2=(0,0,0,2,2,2,1,1,1)$, the
family $\Maj(w_1)\cup\Maj(w_2)$ has $\alpha_2(K(9,4))=96$ members.
The two families induce nonisomorphic subgraphs.
Indeed, in the first graph each vertex $S$ has at
least two neighbors since $[9]-S$ contains at least two points
of $\{1,2,3\}$ or at least three points of $\{4,5,6,7,8\}$,
whereas in the second graph $\{1,2,4,5\}$ has the unique
neighbor $\{6,7,8,9\}$.

In $K(22,10)$, unequal positive weights are necessary to attain
the maximum by two strict weighted majorities. With
$w_1=\ind_{[9]}$ and $w_2=\ind_{[22]-[9]}+2\cdot\ind_{\{10\}}$,
only $182952$ vertices lie outside $\Maj(w_1)\cup\Maj(w_2)$.
For two characteristic vectors the minimum is $184756$.
We shall prove this last assertion in a subsequent paper.

Even with arbitrary weights, two strict weighted majorities
cannot represent every maximum $2$-colorable family.
At the end of Section~\ref{odd-equality} we give examples in $K(2k+1,k)$ for every
$k\ge4$, starting with $K(9,4)$.

For $j=1$ and $n=2k$, let $w=\ind_{[2k]}$. Every $k$-set has
weight $k$, exactly half the total weight. Thus $\Maj(w)$ is empty
and every $k$-set is a tie. Since two $k$-sets are disjoint precisely
when they are complementary, the largest intersecting families of
ties are obtained by choosing one set from each complementary pair.

\begin{conjecture}\label{structure}
For all positive integers $n,k,j$ with $n\ge2k$ and
$1\le j\le n-2k+2$, every maximum $j$-colorable family
$\mathcal F$ in $K(n,k)$ is of the form
\[
 \mathcal F=\left(\bigcup\limits_{i=1}^{j-1}\Maj(w^{(i)})\right)
 \cup\mathcal H,
\]
where $w^{(1)},\ldots,w^{(j)}$ are weight vectors on $[n]$
of total weight $1$ each and $\mathcal H$ is an intersecting
family of $k$-sets such that $w^{(j)}(S)\ge\tfrac12$ for
every $S\in\mathcal H$.
\end{conjecture}

In both conjectures a point may have positive weight in several
of the vectors. Also, the families appearing in the union may
overlap. Assigning each set to one family containing it gives
a proper coloring. In Conjecture~\ref{structure} we ask only
for a representation of the vertex set, so this coloring need
not coincide with a given coloring.

\subsection{Some special cases}

\subsubsection{The two ends of the sequence}

For $n\ge2k$, by the Erd\H{o}s--Ko--Rado theorem \cite{EKR}, we have
\(
                  \alpha_1(K(n,k))=\binom{n-1}{k-1}.
\)
A star has this cardinality. For $n>2k$ every maximum intersecting
family is a star. Thus for $n>2k$ all maximum independent
sets are equivalent under permutations of $[n]$. For $n=2k$ the
description by complementary pairs above verifies
Conjecture~\ref{structure}, while a star still verifies
Conjecture~\ref{size}.

For any $2k$-set $X$, we call each maximum independent
set of $K(2k,k)$ on the ground set $X$ a \emph{selection on $X$}.
At the other end of the sequence, $n-2k+1$ stars with distinct
centers cover all $k$-sets except those contained in the set $A$
of the remaining $2k-1$ points. Since $|A|=2k-1$, for any
two $k$-subsets $S,T$ of $A$ we have
$|S\cap T|=2k-|S\cup T|\ge 2k-|A|=1$.
In fact the family $\binom Ak$ is precisely the majority on
$A$. Thus $n-2k+2$ strict majorities cover the vertex set of
$K(n,k)$. By the theorem of Lov\'asz \cite{Lovasz},
$\alpha_{n-2k+1}(K(n,k))<\alpha_{n-2k+2}(K(n,k))=\binom nk$.
Let $D_j(n,k)=\binom nk-\alpha_j(K(n,k))$, the minimum
number of vertices we must delete from $K(n,k)$ to make the
remaining graph $j$-colorable.
By the theorem of Lov\'asz, $D_{n-2k+1}(n,k)\ge1$.
For $k\ge3$ and $n\ge2k+1$, we obtain the stronger bound
$D_{n-2k+1}(n,k)\ge2k$ by applying Lov\'asz's connectivity
theorem to the neighborhood complex of the remaining graph.
After any deletion of fewer than $2k$ vertices, this complex
is still $(n-2k-1)$-connected, so the chromatic number remains
$n-2k+2$.

For the same range of $k$ and $n$, the bound $2k$ is best
possible for this method. For any two disjoint $k$-sets
$A,B\subseteq[n]$ and any $z\in[n]-(A\cup B)$, deleting the
$2k$ vertices
\[
 \bigl\{(A-\{a\})\cup\{z\}:a\in A\bigr\}
 \ \cup\
 \bigl\{(B-\{b\})\cup\{z\}:b\in B\bigr\}
\]
leaves a graph whose neighborhood complex is no longer
$(n-2k-1)$-connected. We will prove both connectivity
statements in a separate paper.

Kiselev and Kupavskii \cite[\S2.1, Conjecture~2]{KK} approach
the same question using a different simplicial complex. For a
family $\mathcal D$ of deleted vertices, the faces of their complex
are the subsets of $[n]$ all of whose $k$-subsets belong to
$\mathcal D$. Thus its faces of size $k$ are precisely the deleted
vertices. As Florian Frick pointed out to Kiselev and Kupavskii,
Sarkaria's inequality \cite{Sar,KK} relates the chromatic number
of the remaining graph to the index of the deleted join of this
complex with itself. Their conjectured upper bound on this index
would imply the exponential lower bound on $D_{n-2k+1}(n,k)$
discussed below.

\subsubsection{$\alpha_{n-2k+1}$}

The problem of determining $D_{n-2k+1}(n,k)$, under notation $p(n,k)$,
appears explicitly in the problems of the DIMACS/DIMATIA/R\'enyi
working group \cite{DIM}. 

In their study of random Kneser graphs, Kiselev and Kupavskii
\cite[\S2.1, Conjecture~1]{KK} conjectured that for some absolute
constant $c>1$,
\(
                     D_{n-2k+1}(n,k)\ge c^k.
\)
Kiselev and Kupavskii further suggested that the correct exponential base is $3$.
For $k=1$ the graph is complete and one deletion suffices, so
the exponential lower bound requires $k\ge2$. The construction
they give uses $n-2k$ colors and will be described in the
next subsubsection. We first describe a construction using $n-2k+1$
colors.

In this case $j=n-2k+1$, so $n=2k+j-1$. There is a natural
family of examples obtained by taking majorities on disjoint
odd sets. A singleton block gives a star.
For nonnegative integers $a_1,\ldots,a_j$ with sum $k-1$ we have
$\sum\limits_{i=1}^{j}(2a_i+1)=n-1$.
Thus we can partition all but one point $z$ of $[n]$ into $j$
sets $A_i$ of sizes $2a_i+1$. We assign to each $k$-set $S$ the least
color $i$ for which $|S\cap A_i|\ge a_i+1$, if such an $i$ exists.
For any two sets $S,T$ of color $i$, we have
$|S\cap T\cap A_i|\ge 2(a_i+1)-|A_i|=1$.
If a $k$-set $S_0$ is not colored, then $|S_0\cap A_i|\le a_i$
for every $i$. Thus $S_0$ contains at most $\sum\limits_{i=1}^j a_i=k-1$
points of $[n]-\{z\}$. Since $|S_0|=k$, we have $z\in S_0$
and $|S_0\cap A_i|=a_i$ for every $i$.

For each nonnegative integer $t$, let $h(t)=\binom{2t+1}{t}$.
The number of uncolored vertices in this construction is
$\prod\limits_{i=1}^j h(a_i)$. A $j$-tuple $(a_1,\ldots,a_j)$ is
called \emph{balanced} if any two entries differ by at most $1$.
We denote the minimum number of vertices left uncolored by this
construction by
\[
 B_j(k)=\min\limits_{\substack{a_1,\ldots,a_j\in\mathbb Z_{\ge0}\\
                              a_1+\cdots+a_j=k-1}}
             \prod\limits_{i=1}^j h(a_i).
\]
Among $j$-tuples of nonnegative integers with sum $k-1$, precisely
the balanced $j$-tuples attain this minimum. Indeed,
$\frac{h(t+1)}{h(t)}=4-\frac{2}{t+2}$
is strictly increasing in $t$. If $a_i\ge a_\ell+2$, then
transferring one unit from $a_i$ to $a_\ell$ multiplies the product by
$\frac{h(a_\ell+1)}{h(a_\ell)}\frac{h(a_i-1)}{h(a_i)}<1$.
Thus every $j$-tuple attaining the minimum is balanced. All balanced $j$-tuples of this sum
are permutations of one another and give the same product.

For a balanced $j$-tuple $(a_1,\ldots,a_j)$ of sum $k-1$, we can
obtain different families of $B_j(k)$ uncolored vertices by varying
only the last color class. Let $A_j'=A_j\cup\{z\}$.
From each pair of complementary $(a_j+1)$-subsets of $A_j'$
we choose one member. The family $\Sel$ of chosen sets is an
arbitrary maximum independent set of $K(2a_j+2,a_j+1)$ on $A_j'$.
We keep the first $j-1$ color classes unchanged. Among the remaining
$k$-sets $S$, we assign color $j$ to those for which either $|S\cap
A_j'|\ge a_j+2$ or $S\cap A_j'\in\Sel$. Any two sets in this last
class meet in $A_j'$, since otherwise their intersections with $A_j'$
would be complementary members of $\Sel$.

For each uncolored $k$-set $S$ we have $|S\cap A_i|\le a_i$
for $i<j$ and $|S\cap A_j'|\le a_j+1$. Since these upper bounds
sum to $k$, equality holds throughout.
Thus the family of uncolored vertices is
\begin{equation}\label{holes}
 \left\{T_1\cup\cdots\cup T_{j-1}\cup T:
  \ T_i\in\tbinom{A_i}{a_i}\ (i<j),\
  T\in\tbinom{A_j'}{a_j+1}-\Sel\right\}.
\end{equation}
Different choices of $\Sel$ give different families in~\eqref{holes}.
Since there are $\tfrac12\binom{2a_j+2}{a_j+1}=h(a_j)$ choices
for $T$, each of these families has cardinality $B_j(k)$.

For $j=n-2k+1$, we propose the following more precise form of
Conjectures~\ref{size} and~\ref{structure}.

\begin{conjecture}\label{drop-conj}
For integers $k\ge2$ and $j\ge1$, let $n=2k+j-1$. Then
\[
                    \alpha_j(K(n,k))=\binom nk-B_j(k).
\]
A $j$-colorable family $\mathcal F$ achieves this
maximum if and only if $\binom{[n]}k-\mathcal F$ has the
form~\eqref{holes} for a balanced $j$-tuple of sum $k-1$.
\end{conjecture}

For $j=1$, the maximum independent sets of $K(2k,k)$ are precisely
the selections on $[2k]$. For $j=2$ we prove both assertions in this
paper.
When $j\ge k-1$, equivalently $n\ge3k-2$, a balanced $j$-tuple consists
of $k-1$ entries equal to $1$ and the remaining entries equal to
$0$. Consequently the conjectured number of deletions is $3^{k-1}$.
In the construction with a spare point, each uncolored set
contains this point and one point of each of $k-1$ disjoint triples.
More generally, for $0\le t\le\lfloor(k-1)/2\rfloor$ and
$n=3k-2-t$, we have $j=k-1-t$. A balanced $j$-tuple has $t$
entries equal to $2$ and $k-1-2t$ entries equal to $1$.
Since $h(2)=10$ and $h(1)=3$, the predicted number of deletions is
$10^t3^{k-1-2t}=3^{k-1}(10/9)^t$.
In particular, for $k\ge3$ and $n=3k-3$, one block of size $5$
replaces two triples.

\subsubsection{$\alpha_{n-2k}$}

The construction of Kiselev and Kupavskii \cite[\S2.1]{KK}
is particularly transparent for $n=3k$. Their ground set is
partitioned into $k$ triples. The $i$th family consists of the
$k$-sets containing at least two points of the $i$th triple.
A set which belongs to none of the families contains at most one
point of each triple. Since it has $k$ elements, it contains
exactly one point of each triple. Thus precisely $3^k$ sets are
missed. For $n>3k$ they first use $n-3k$ stars and apply the same
construction to the remaining $3k$ points. In both cases the number
of colors is $(n-3k)+k=n-2k$. Thus for every $n\ge3k$ we have
$\alpha_{n-2k}(K(n,k))\ge\binom nk-3^k$.
There is a direct way to see the effect of one additional color.
For a triple $\{x,y,z\}$ we can replace the majority on this triple
by the two stars with centers $x$ and $y$. Every $k$-set containing
at least two points of the triple contains at least one of $x$ and
$y$. Of the $3^k$ previously uncolored sets, precisely the $3^{k-1}$
sets containing $z$ remain uncolored.
When $n=3k$, deleting $x$ and $y$ from the ground set leaves $k-1$
disjoint triples and the point $z$. Thus on the remaining $3k-2$
points we obtain precisely the construction in which each of the $k-1$
color classes is the majority on one of these triples.

Here $j=n-2k\ge1$. The union of $j$ stars with distinct centers
misses the $\binom{2k}k$ sets on the remaining $2k$ points.
On the other hand, $n=2k+j$ allows a partition of the whole
ground set into $j$ odd blocks of sizes $2a_i+1$ with
$\sum\limits_i a_i=k$. A $k$-set belongs to none of the majorities on
these blocks precisely when it contains exactly $a_i$ points of the
$i$th block for every $i$. We obtain
\[
 D_j(2k+j,k)\le\min\left\{\binom{2k}k,B_j(k+1)\right\}.
\]
For $j\ge3$ we ask whether equality holds. When $j\ge k$, a
balanced $j$-tuple of sum $k$ has $k$ ones and $j-k$ zeros, so the
second construction is exactly that of Kiselev and Kupavskii.
For $k=4$ and $j\ge4$, the construction with stars leaves $70$
vertices uncolored and the construction with triples leaves $81$. For
$k=5$ and $j\ge5$, the corresponding numbers are $252$ and $243$.
For $j=2$ we give an example below in which unequal point
weights yield fewer deletions than either construction.

\subsubsection{$\alpha_2(K(n,k))$}

For $n=2k+s$ with $s\ge1$, the following example explains
the role of unequal weights in Conjecture~\ref{size}. For an
integer $a$ with $0\le a\le k-1$, we choose a $(2a+1)$-subset
$A$ of $[n]$. We assign color $1$ to every $k$-set containing at
least $a+1$ points of $A$. For a fixed point $y\in[n]-A$, we define
the weight vector $w=\ind_{[n]-A}+s\ind_{\{y\}}$.
Thus $y$ has weight $s+1$, the other points outside $A$ have
weight $1$, and the points of $A$ have weight $0$. The total
weight is $2(k-a+s)-1$. Thus a $k$-set $S$ belongs to $\Maj(w)$
precisely when $w(S)\ge k-a+s$. We assign color $2$ to every member
of $\Maj(w)$ that has not received color $1$.

If a $k$-set $S$ does not belong to the majority on $A$, then $|S\cap A|\le a$.
Let $i=a-|S\cap A|$. Thus $i\ge0$ and
$w(S)=k-a+i+s\langle\ind_{\{y\}},\ind_S\rangle$.
If $y\in S$, then $S$ receives color $2$. If $y\notin S$, then $S$
remains uncolored precisely when $i<s$. There are $2(k-a)+s-2$ points
outside $A\cup\{y\}$.
For a fixed $i<s$, we must therefore choose $a-i$ points of
$A$ and $k-a+i$ points outside $A\cup\{y\}$. With the convention
$\binom uv=0$ if either $v<0$ or $v>u$, the number $H_a(k,s)$ of
uncovered sets is
\[
 H_a(k,s)=\sum\limits_{i=0}^{s-1}
            \binom{2a+1}{a-i}\binom{2(k-a)+s-2}{k-a+i}.
\]

\begin{conjecture}\label{two-conj}
Let $k$ and $s$ be positive integers. The maximum
$\alpha_2(K(2k+s,k))$ is achieved by the preceding construction
with $a$ chosen to minimize $H_a(k,s)$. Equivalently,
\[
             \alpha_2(K(2k+s,k))=\binom{2k+s}k-
                          \min\limits_{0\le a<k}H_a(k,s).
\]
\end{conjecture}

For $a=0$, the set $A$ consists of a single point $x$. The first
color class is the star with center $x$. Among the $k$-sets avoiding
$x$, those containing $y$ have weight $k+s$ and the others have
weight $k$. Thus the colored vertices form the union of the two stars
with centers $x$ and $y$.

In $K(22,10)$ the union of two stars with distinct centers leaves
$\binom{20}{10}=184756$ vertices uncovered. The majorities on two
disjoint $11$-sets leave $h(5)^2=462^2=213444$ vertices uncovered.
With $s=2$ and $a=4$ we obtain
$H_4(10,2)=\binom94\binom{12}6+ \binom93\binom{12}7=182952$.
Thus the distinguished point of weight $3$ allows us to cover
$184756-182952=1804$ more vertices than two stars.

For $s=1$ there is only one term in the sum and
$H_a(k,1)=h(a)h(k-1-a)$. For a balanced pair $(a,k-1-a)$ this product
is $B_2(k)$. The weighted construction also has a direct
interpretation
in terms of selections. Indeed, outside $A$ there are
$2(k-a)$ points. A $(k-a)$-subset of $[n]-A$
has weight at least $k-a+1$ exactly when it contains $y$.
Exactly one member of each complementary pair of such subsets contains $y$,
so this rule gives a selection as in~\eqref{holes}.

\section{The largest induced bipartite subgraphs of odd graphs}\label{two-blocks}

We denote the odd graph $K(2k+1,k)$ by $O_k$. Its chromatic
number is $3$. Thus $\alpha_2(O_k)$ is the only term between the
two ends of the sequence considered in Section~1.

For nonnegative integers $a,b$ with $a+b=k-1$, the set $[2k+1]$
is the disjoint union of two sets $A,B$ of sizes $2a+1,2b+1$
and a singleton $\{z\}$.
We color a $k$-set $S$ red if $|S\cap A|\ge a+1$ and blue if $|S\cap
B|\ge b+1$. The two color classes are disjoint, since a member of
both would have at least $a+b+2=k+1$ points. The
$h(a)h(b)$ uncolored vertices are precisely the sets consisting
of $z$, $a$ points of $A$ and $b$ points of $B$.

The question of determining $\alpha_2(O_k)$ goes back to the
work of F\"uredi \cite{Fur} and Frankl and F\"uredi \cite{FF}.
Among those who considered the problem in the early 2000s were
Chris Godsil, Gordon Royle, Claude Tardif and Huajun Zhang.
The small cases already illustrate the role of majorities.
For $k\ge2$, Godsil and Royle \cite[Lemma~9.7.1]{GR} apply the
eigenvalue interlacing theorem to the adjacency matrix of $O_k$
and the principal submatrix corresponding to an induced bipartite
subgraph. Using the symmetry of the spectrum of a bipartite graph
about $0$, they obtain
$\alpha_2(O_k)\le\binom{2k}k+\binom{2k}{k-2}$.

For $k=2$, the inequality of Godsil and Royle gives
$\alpha_2(O_2)\le7$. The union of two stars with distinct centers
has $\binom52-\binom32=7$ vertices. Thus $\alpha_2(O_2)=7$.

For $k=3$, the inequality gives $\alpha_2(O_3)\le26$.
In $O_3$ the union of two stars with distinct centers has only
$\binom73-\binom53=25$ vertices. The union of the majorities on
two disjoint triples has $\binom73-3^2=26$ vertices.
Thus $\alpha_2(O_3)=26$.

For $k=4$, the inequality gives $\alpha_2(O_4)\le98$.
In $O_4$ the union of two stars with distinct centers has
$\binom94-\binom74=91$ vertices. Godsil and Royle \cite{GR}
credit Claude Tardif with the construction of an induced bipartite
subgraph of $O_4$ of order $96$. We obtain the same order by taking
the union of the majorities on two disjoint sets of sizes $3$ and $5$.
Each $4$-set outside this union contains the point outside both sets,
one point of the $3$-set and two points of the $5$-set. Thus the union
has $\binom94-3\binom52=96$ members. Gordon Royle verified
computationally that $\alpha_2(O_4)=96$
(personal communication). More generally, Kuryatnikova, Sotirov
and Vera \cite{KSV} used semidefinite programming to derive upper
bounds on the maximum order of an induced $j$-colorable subgraph.
Their results include upper bounds on $\alpha_2(K(n,k))$.

An equivalent expression for the proposed value for general $k$
appears in Zhang's 2013 slides \cite[slide~28]{Zhang}.
Bre\v{s}ar and Valencia-Pabon \cite[Proposition~9 and Lemma~10]{BV}
compared their constructions with the lower bound in the book of
Godsil and Meagher \cite{GM} and showed that all three counts
agree. They asked in \cite[Problem~1]{BV} whether this common
lower bound is sharp. Here we answer their question
affirmatively.

\begin{theorem}\label{odd-main}
For every positive integer $k$ and for the nonnegative integers
$a,b$ satisfying $a+b=k-1$ and $a\le b\le a+1$,
\[
 \alpha_2(K(2k+1,k))=\binom{2k+1}{k}
                -\binom{2a+1}{a}\binom{2b+1}{b}.
\]
\end{theorem}

We also consider a weighted version of the problem. A partial
two-coloring consists of a red family $\Rfam$ and a blue family
$\Bfam$ of $k$-sets. Within each family, any two members have at
least one point in common. No $k$-set belongs to both families.
We assign a nonnegative weight $\lambda$ to red and a nonnegative
weight $\mu$ to blue. Each red vertex contributes $\lambda$ and
each blue vertex contributes $\mu$, independently of the points
it contains. In Section~1 we assigned weights to the points of
the ground set. Here we assign them to the colors.
Our proof determines the maximum of $\lambda|\Rfam|+\mu|\Bfam|$.
In Theorem~\ref{selectors}, for $\lambda,\mu>0$, we characterize
all partial two-colorings attaining this maximum. In particular,
for $\lambda=\mu=1$, we obtain all proper two-colorings of all
induced bipartite subgraphs of $O_k$ of order $\alpha_2(O_k)$.

\section{A comparison of the sizes of the two color classes}\label{sec-comparison}

\subsection{Shifting the two families}

A partial two-coloring of $O_k$ is an ordered pair $(\Rfam,\Bfam)$
of families of $k$-sets. Each family is intersecting, and no
$k$-set belongs to both families. For $i<j$, the left shift of
a set containing $j$ and missing $i$ replaces $j$ by $i$. In
a left shift of a family, this replacement is made only if the
resulting set does not already belong to the family. The right
shift is defined by interchanging $i$ and $j$.

We use the simultaneous shifts of F\"uredi \cite{Fur}, as in
Frankl and F\"uredi \cite[Lemma~1]{FF}.
For a fixed pair $i<j$, we simultaneously shift the red
family to the left and the blue family to the right. Whenever a set
$S$ is replaced by a set $T$, we assign to $T$ the color that $S$
had before the shift. If $T$ already had the other color, then the
shift of the other family replaces $T$ by $S$, so the two sets
exchange colors. Thus the two families remain disjoint and the size of
each family is unchanged.

We show that the red family remains intersecting after a left shift.
Suppose that two red sets are disjoint after the shift. They could
not both have been red before the shift, since the red family was
intersecting. They could not both have become red in the shift either, since
every set that becomes red contains $i$.

Let $T$ be the set that was already red and let $S'$ be the set
that became red. Thus the shift replaced a red set $S$ by
$S'=(S-\{j\})\cup\{i\}$. Since $S$ meets $T$ and $S'$ is
disjoint from $T$, we have $S\cap T=\{j\}$ and $i\notin T$.
The shift did not replace $T$ by $T'=(T-\{j\})\cup\{i\}$.
Hence $T'$ was already red before the shift. But $S$ and $T'$
are disjoint, a contradiction.

Interchanging $i$ and $j$ in this argument shows that the blue
family also remains intersecting.

Whenever some set moves, the integer
$\sum\limits_{S\in\Rfam}\sum\limits_{x\in S}x- \sum\limits_{S\in\Bfam}\sum\limits_{x\in S}x$
decreases. Since there are only finitely many colorings, we
eventually obtain a coloring in which the red family is closed
under all left shifts and the blue family under all right shifts.
Since each shift preserves the sizes of both color classes, it
suffices to prove the upper bound on $|\Rfam|+|\Bfam|$ for this
coloring. To determine all colorings attaining equality, we will also
examine which colorings could have preceded each shift.

\subsection{The paths corresponding to the vertices}

We represent each vertex of $O_k$ by a path in an
auxiliary directed graph with vertex set $\mathbb Z^2$. From each
vertex $(x,y)$ there are two outgoing arcs, one to $(x+1,y+1)$ and one to
$(x+1,y-1)$. We call the first arc an \emph{up-step} and the second
a \emph{down-step}. By a \emph{lattice path} we mean a directed
path in this graph.

For a lattice path $P$ of length $n$ starting at $(0,0)$ and
$0\le i\le n$, let $H_P(i)$ denote the second coordinate of the
vertex reached after $i$ steps. We call $H_P(i)$ the \emph{height}
of $P$ at time $i$.

For each nonnegative integer $n$ and each subset $S$ of $[n]$,
let $P_{n,S}$ be the lattice path of length $n$ starting at $(0,0)$
whose $i$th step is an up-step if $i\in S$ and a down-step if
$i\notin S$. Conversely, the positions of the up-steps of any
such path determine $S$. When $n$ is clear from the context,
we abbreviate $P_{n,S}$ to $P_S$ and $H_{P_S}(i)$ to $H_S(i)$.

With $[0]=\varnothing$, the first $i$ steps of $P_S$ consist of
$|S\cap[i]|$ up-steps and $i-|S\cap[i]|$ down-steps. Thus
$H_S(i)=2|S\cap[i]|-i=2\langle\ind_S,\ind_{[i]}\rangle-i$.
In particular, $P_S$ ends at $(n,2|S|-n)$.

The vertices of $O_k$ therefore correspond bijectively to the
lattice paths from $(0,0)$ to $(2k+1,-1)$. Two vertices $S$ and $T$
intersect as sets precisely when there is a position at which
both $P_S$ and $P_T$ have an up-step. Thus $S$ and $T$ are adjacent
in $O_k$ precisely when at each position at most one of the two
paths has an up-step. We give $P_S$ the color of $S$ if $S$ is
colored and leave $P_S$ uncolored otherwise.

\begin{figure}[htbp]
\centering
\begin{tikzpicture}[x=1.62cm,y=.92cm,
  route/.style={line width=1pt,line join=round,line cap=round}]
\foreach \i in {0,...,7}{
  \draw[black!16,thin] (\i,-3)--(\i,3);
  \node[below,font=\small] at (\i,-3.08) {$\i$};
}
\foreach \h in {-3,...,3}{
  \draw[black!16,thin] (0,\h)--(7,\h);
  \node[left,font=\small] at (-.06,\h) {$\h$};
}
\draw[black!45,thin] (0,0)--(7,0);
\node[above right,font=\small] at (0,3.12) {$H_S(i)$};
\node[right,font=\small] at (7.15,-3.37) {$i$};
\draw[route,red!78!black]
  (0,0)--(1,1)--(2,2)--(3,1)--(4,0)--(5,1)--(6,0)
  --([yshift=.5mm]6.08,-.08)--([yshift=.5mm]6.92,-.92)--(7,-1);
\draw[route,blue!75!black]
  (0,0)--([yshift=-.5mm].08,-.08)--([yshift=-.5mm].92,-.92)
  --(1,-1)--(2,-2)--(3,-1)--(4,-2)--(5,-3)--(6,-2)--(7,-1);
\draw[route,green!42!black]
  (0,0)--([yshift=.5mm].08,-.08)--([yshift=.5mm].92,-.92)
  --(1,-1)--(2,0)--(3,-1)--(4,0)--(5,-1)--(6,0)
  --([yshift=-.5mm]6.08,-.08)--([yshift=-.5mm]6.92,-.92)--(7,-1);
\foreach \i/\h in {0/0,1/1,1/-1,2/2,2/0,2/-2,3/1,3/-1,
                    4/0,4/-2,5/1,5/-1,5/-3,6/0,6/-2,7/-1}
  \draw[draw=black!80,fill=white,line width=.7pt] (\i,\h) circle (2pt);
\end{tikzpicture}

\caption[Three vertices of $K(7,3)$]{%
\textcolor{red!78!black}{$\{1,2,5\}$}\qquad
\textcolor{blue!75!black}{$\{3,6,7\}$}\qquad
\textcolor{green!42!black}{$\{2,4,6\}$}}
\label{fig:seven-paths}
\end{figure}
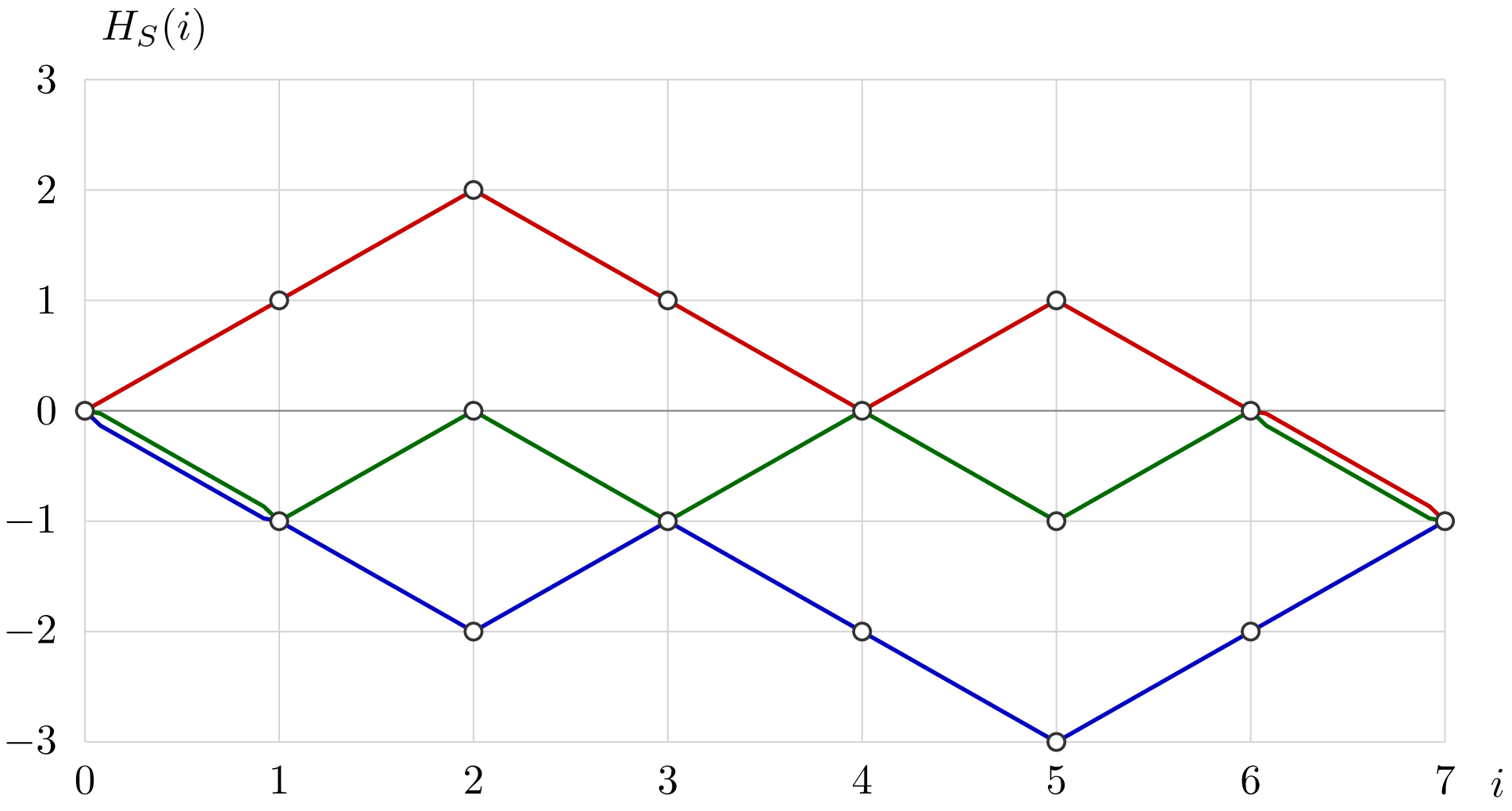

For example, in $K(7,3)$ let $A=\{1,2,3\}$ and $B=\{5,6,7\}$.
We color a triple red if it contains at least two points of $A$
and blue if it contains at least two points of $B$.
Figure~\ref{fig:seven-paths} shows the paths of a red triple, a blue
triple and an uncolored triple, drawn in dark green. The paths are drawn slightly apart where they
coincide on the first and last steps.
The red and blue triples are disjoint, so their paths
have no common up-step position. The uncolored triple meets the
red one at $2$ and the blue one at $6$.

For two paths $P$ and $Q$ of the same length starting at $(0,0)$,
we say that $Q$ lies \emph{weakly above} $P$, and that $P$ lies
\emph{weakly below} $Q$, if $H_P(i)\le H_Q(i)$ at every time $i$.
When a left shift replaces $j\in S$ by $i\notin S$ with $i<j$,
the height of the path increases by $2$ at times $i,\ldots,j-1$
and does not change at any other time.

Conversely, suppose that $S$ and $T$ are $k$-subsets of $[2k+1]$
and that $P_T$ lies weakly above $P_S$. Let $s_1<\cdots<s_k$ and
$t_1<\cdots<t_k$ be the elements of $S$ and $T$, respectively.
For each $m\in[k]$, the inequality $H_T(s_m)\ge H_S(s_m)$ gives
$|T\cap[s_m]|\ge |S\cap[s_m]|=m$.
Thus $t_m\le s_m$. We can transform $S$ into $T$ by treating the
elements in increasing order and replacing $s_m$ by $t_m$ whenever
$t_m<s_m$. Indeed, at that stage the elements already treated are
smaller than $t_m$ and the remaining elements are larger than $t_m$.
Hence each replacement is a left shift.

Since the red family is closed under left shifts, every path from
$(0,0)$ to $(2k+1,-1)$ lying weakly above a red path is red.
Similarly, every such path lying weakly below a blue path is blue.

We now use these two properties to compare the sizes of the color
classes. Every path from $(0,0)$ to $(2k+1,-1)$ has at least one
down-step from height $0$ to height $-1$. We distinguish the last
such step on each red path and the first such step on each blue
path. This choice allows us to raise the part of a red path before
the distinguished step and to lower the part of a blue path after
it without changing the position of the distinguished step.

A path can visit height $0$ only after an even number of steps,
since by then it has taken equally many up-steps and down-steps.
For $0\le p\le k$, let $r_p$ and $b_p$ be the numbers of red and
blue paths, respectively, whose distinguished step is at position
$2p+1$. Thus $r_p$ counts the red paths whose last visit to height
$0$ is at time $2p$, and $b_p$ counts the blue paths whose first
visit to height $-1$ is at time $2p+1$. Since each colored path is
counted once, we have
$|\Rfam|=\sum\limits_{p=0}^k r_p$ and $|\Bfam|=\sum\limits_{p=0}^k b_p$.

For a fixed $p$, let $q=k-p$. On either side of the distinguished
step the path has equally many up-steps and down-steps. Indeed,
the first $2p$ steps lead from $(0,0)$ to $(2p,0)$, and the last
$2q$ steps lead from $(2p+1,-1)$ to $(2k+1,-1)$.

We call a lattice path a \emph{balanced path} if it has
equally many up-steps and down-steps. Equivalently, its initial
and final heights are equal. For each nonnegative integer $t$,
let $\mathcal B_t$ denote the family of balanced paths of length
$2t$ starting at $(0,0)$. Each of these paths has $t$ up-steps, so
$\mathcal B_t=\{P_{2t,S}:S\in\tbinom{[2t]}t\}$.
A balanced path starting at $(0,0)$ that never goes below height
$0$ is called a \emph{Dyck path}.
For each nonnegative integer $t$, let $\Dy_t$ denote
the family of Dyck paths of length $2t$ and let $\mathrm{Cat}_t=|\Dy_t|$
be the $t$th Catalan number.
The empty path is the only member of $\Dy_0$.

We denote an up-step by $\up$ and a down-step by $\ddn$. When
concatenating paths, we translate each successive path so that
it starts where the preceding path ends. With this convention,
each path counted by either $r_p$ or $b_p$ has the form
$P\,\ddn\,Q$ with $P\in\mathcal B_p$ and $Q\in\mathcal B_q$.

On a red path the distinguished step follows the last visit to
height $0$. The rest of the path never rises above height $-1$,
so $Q$ never rises above height $0$ when drawn from $(0,0)$.
For a balanced path $V$, let $-V$ denote its reflection in the horizontal
axis, so that $H_{-V}(i)=-H_V(i)$. Thus $Q=-V$ for some
$V\in\Dy_q$. On a blue path the distinguished step ends at the
first visit to height $-1$, so $P\in\Dy_p$. We have shown that
the two families of paths have the following forms.
\[
 \begin{array}{lll}
 \text{Paths counted by }r_p & P\,\ddn\,(-V),
       & P\in\mathcal B_p,\quad V\in\Dy_q,\\
 \text{Paths counted by }b_p & U\,\ddn\,Q,
       & U\in\Dy_p,\quad Q\in\mathcal B_q.
 \end{array}
\]

The paths of the form $U\,\ddn\,(-V)$ with $U\in\Dy_p$ and
$V\in\Dy_q$ have just one down-step from height $0$ to height
$-1$. We call them the \emph{comparison paths at $p$}. The \emph{comparison array at $p$} is the $\mathrm{Cat}_p\times \mathrm{Cat}_q$ table
whose rows are indexed by $U\in\Dy_p$ and whose columns are indexed
by $V\in\Dy_q$. The entry in row $U$ and column $V$ is the
comparison path $U\,\ddn\,(-V)$.
Each entry is either red, blue or uncolored.

For a balanced path $P$, let $|P|$ be the Dyck path obtained by reflecting
across the horizontal axis each portion of $P$ below that axis.
Thus $H_{|P|}(i)=|H_P(i)|$ at every time $i$.

\begin{figure}[htbp]
\centering
\begin{tikzpicture}[x=.46cm,y=.58cm,line join=round,line cap=round]
\foreach \i/\lab/\a/\b in {0/P/1/-1,10/{-P}/-1/1,20/{|P|}/1/1}{
  \begin{scope}[shift={(\i,0)}]
    \draw[gray] (0,0)--(8,0);
    \foreach \j in {0,...,8}
      \node[below,font=\scriptsize] at (\j,-2.1) {$\j$};
    \node[above] at (4,2.2) {$\lab$};
    \draw[black,line width=1.15pt]
      (0,0)--(1,\a)--(2,{2*\a})--(3,\a)--(4,0);
    \draw[orange!87!black,line width=1.6pt]
      (4,0)--(5,\b)--(6,{2*\b})--(7,\b)--(8,0);
  \end{scope}
}
\end{tikzpicture}
\caption{The paths $P$, $-P$ and $|P|$.}
\label{fig:reflected-bridge}
\end{figure}
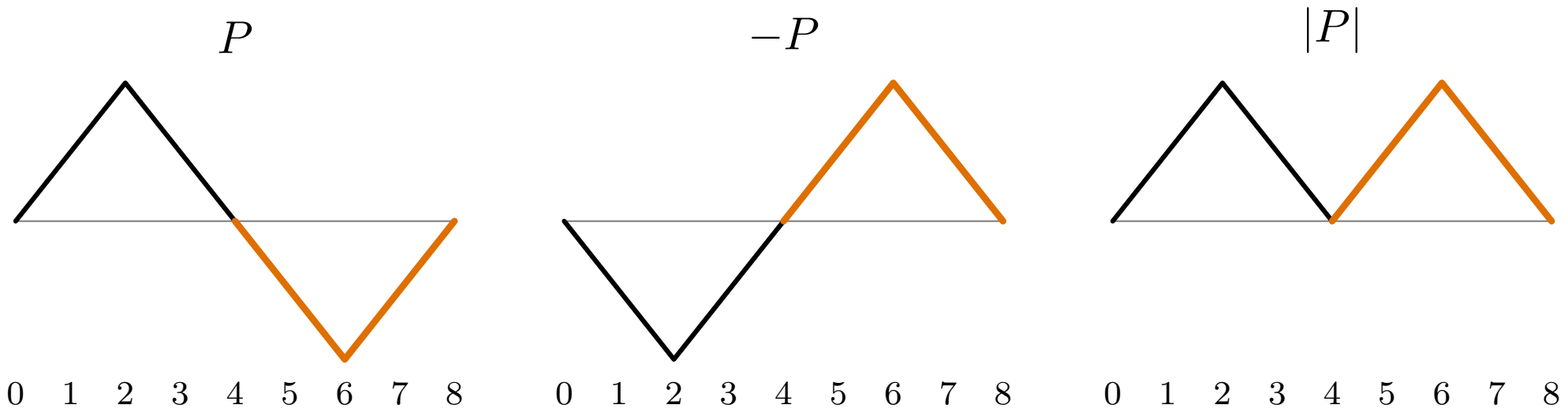

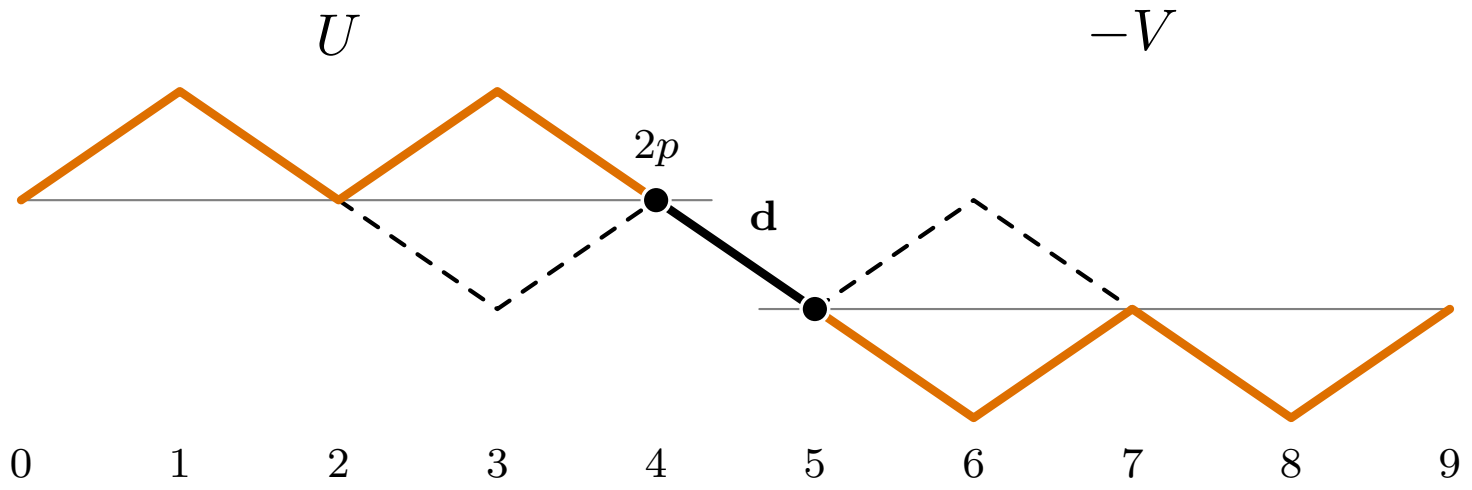
\begin{figure}[ht]
\centering
\begin{tikzpicture}[x=1.05cm,y=.72cm,line join=round,line cap=round]
\draw[gray] (0,0)--(4.35,0) (4.65,-1)--(9,-1);
\foreach \j in {0,...,9}
  \node[below,font=\scriptsize] at (\j,-2.1) {$\j$};
\draw[black,thick,dashed]
  (2,0)--(3,-1)--(4,0) (5,-1)--(6,0)--(7,-1);
\draw[orange!87!black,line width=1.6pt]
  (0,0)--(1,1)--(2,0)--(3,1)--(4,0)
  (5,-1)--(6,-2)--(7,-1)--(8,-2)--(9,-1);
\draw[black,line width=1.6pt] (4,0)--(5,-1);
\foreach \x/\y in {4/0,5/-1}
  \filldraw[fill=black,draw=white,line width=.65pt] (\x,\y) circle (2.6pt);
\node[above] at (2,1.15) {$U$};
\node[above] at (7,1.15) {$-V$};
\node[above,font=\scriptsize] at (4,.12) {$2p$};
\node[above right,font=\scriptsize] at (4.46,-.46) {$\ddn$};
\end{tikzpicture}
\caption{A comparison path for $p=q=2$.}
\label{fig:comparison-example}
\end{figure}

In Figure~\ref{fig:reflected-bridge}, both excursions are reflected
in $-P$, but only the second is reflected in $|P|$.
In Figure~\ref{fig:comparison-example}, the solid line represents
$U\,\ddn\,(-V)$. A red path may follow the dashed steps on the left
and a blue path the dashed steps on the right.

If $P\,\ddn\,(-V)$ is red, then $|P|\,\ddn\,(-V)$ is red since
it lies weakly above the given path. Similarly, if $U\,\ddn\,Q$
is blue, then $U\,\ddn\,(-|Q|)$ is blue since it lies weakly
below the given path. Thus the red and blue paths give disjoint
sets of entries in the array. However, different balanced paths can give the same
Dyck path. For example, $P$ and $-P$ have the same absolute value.

\subsection{A counting lemma for balanced paths}

For a fixed $V\in\Dy_q$, we need to bound the number of balanced paths
$P\in\mathcal B_p$ for which the comparison path $|P|\,\ddn\,(-V)$
is red. Similarly, for a fixed $U\in\Dy_p$, we need to bound the
number of balanced paths $Q\in\mathcal B_q$ for which the comparison path
$U\,\ddn\,(-|Q|)$ is blue.
The following lemma gives a bijection between balanced paths of length $2t$
and Dyck paths of the same length with either the origin or one
up-step marked. If a balanced path $P$ corresponds to a marked Dyck path
$U$, then $H_U(i)\ge |H_P(i)|$ for every $0\le i\le 2t$.

\begin{lemma}\label{fold-count}
For each nonnegative integer $t$, there is a bijection from the
balanced paths $P$ of length $2t$ to the Dyck paths $U$ of
the same length with either the origin or one of their up-steps
marked. For each $0\le i\le 2t$, the heights of $P$ and $U$ after $i$ steps
satisfy $|H_P(i)|\le H_U(i)$.

Let $\mathcal U\subseteq\Dy_t$ be a family of Dyck paths such that
whenever $U\in\mathcal U$ and $V\in\Dy_t$ lies weakly above $U$,
we also have $V\in\mathcal U$. Then
\[
  \big|\{P\in\mathcal B_t:\ |P|\in\mathcal U\}\big|
                     \le (t+1)|\mathcal U|.
\]
Equality holds if and only if either $\mathcal U=\varnothing$ or
$\mathcal U=\Dy_t$.
\end{lemma}
\begin{proof}
We use the parenthesis matching of Greene and Kleitman \cite{GK}.
We read the steps of a balanced path $P$ from left to right. Each up-step
opens a parenthesis. At a down-step we close the most recent
parenthesis that is still open. If none is open, the down-step
remains unmatched. An up-step is unmatched if its parenthesis
is still open at the end of the balanced path.

A balanced path has equally many up-steps and down-steps. Since each
matched pair uses one of each, the numbers of unmatched up-steps
and unmatched down-steps are equal. Let $d$ be this common number.
After any number of steps, the height is the number of parentheses
still open minus the number of unmatched down-steps so far.
For $1\le j\le d$, let $i_j$ be the position of the $j$th
unmatched down-step, counted from left to right. Immediately
after this step no parenthesis is open, so $H_P(i_j)=-j$.
The height never falls below $-d$. Thus the minimum height is
$-d$, and $d=0$ precisely when $P$ is a Dyck path.

The unmatched steps need not be consecutive. However, every
unmatched down-step precedes every unmatched up-step. Otherwise
an up-step that remains unmatched would still be available when
we encounter an unmatched down-step. Moreover, no matched pair
encloses an unmatched step. Between the two steps of a matched
pair, the opening parenthesis is available to any down-step,
and any new parenthesis must close before this one closes.
Consequently the steps between successive unmatched steps form
a Dyck path relative to their starting height. The same holds for
the initial and final portions.

For $d>0$, let $s_j$ be the $j$th unmatched step from the left,
where $1\le j\le 2d$. Thus $s_j=\ddn$ for $1\le j\le d$
and $s_j=\up$ for $d<j\le 2d$. We have the unique decomposition
\[
 P=P_0\,s_1\,P_1\,s_2\,P_2\,\cdots\,s_{2d}\,P_{2d}.
\]
Here $P_0$ precedes $s_1$, $P_{2d}$ follows $s_{2d}$, and for
$1\le j<2d$ the path $P_j$ lies between $s_j$ and $s_{j+1}$.
Each $P_j$ is a Dyck path translated to its starting height,
possibly an empty one.

We obtain $U$ by changing each unmatched down-step to an up-step
and each unmatched up-step to a down-step. Each $P_j$ keeps its
sequence of steps. If we temporarily omit these Dyck paths, the
remaining sequence changes from $\ddn^d\up^d$ to $\up^d\ddn^d$,
where an exponent denotes repetition. Thus $U$ is a Dyck path.
The changed steps form $d$ nested pairs, and we mark the up-step
at position $i_d$, the last of the $d$ new up-steps. If $d=0$,
we take $U=P$ and mark the origin.

For example, in $P=\ddn\up\ddn\ddn\up\up$ the second and third
steps are matched. The unmatched down-steps are at positions
$i_1=1$ and $i_2=4$, and the unmatched up-steps are at positions
$5$ and $6$. Thus $d=2$ and the marked path is
$U=\up\up\ddn\underline{\up}\ddn\ddn$.
In Figure~\ref{fig:marked-bridge}, the four solid orange
steps change direction, while the two dashed black steps remain
unchanged. The dot marks the fourth step of $U$ because the last
unmatched down-step of $P$ occurs at position $4$.

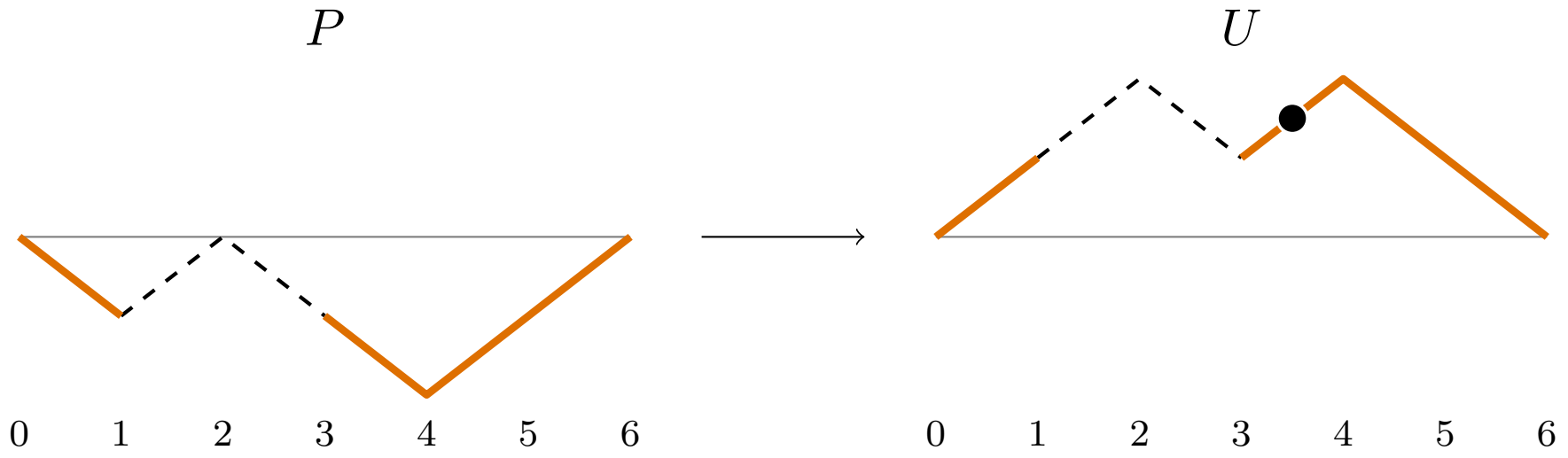
\begin{figure}[htbp]
\centering
\begin{tikzpicture}[x=.76cm,y=.59cm]
\foreach \i in {0,9}{
 \draw[gray] (\i,0)--++(6,0);
 \foreach \j in {0,...,6} \node[below,font=\scriptsize] at (\i+\j,-2.1) {$\j$};}
\draw[black,thick,dashed] (1,-1)--(2,0)--(3,-1)
 (10,1)--(11,2)--(12,1);
\draw[orange!87!black,line width=1.6pt,line join=round]
 (0,0)--(1,-1) (3,-1)--(4,-2)--(5,-1)--(6,0)
 (9,0)--(10,1) (12,1)--(13,2)--(14,1)--(15,0);
\filldraw[fill=black,draw=white,line width=.65pt] (12.5,1.5) circle (3.2pt);
\node[above] at (3,2.2) {$P$};
\node[above] at (12,2.2) {$U$};
\draw[->] (6.7,0)--(8.3,0);
\end{tikzpicture}
\caption{A balanced path and its marked Dyck path.}
\label{fig:marked-bridge}
\end{figure}

To recover $P$ from $U$ and its mark, we first match the steps
of $U$. A pair with up-step at position $r$ and down-step at
position $s$ is open after $i$ steps if $r\le i<s$.
If the origin is marked, we leave $U$ unchanged. Otherwise we
reverse the direction of both steps of every pair open immediately
after the marked up-step. In the example these pairs are $(1,6)$
and $(4,5)$. The pair $(2,3)$ has already closed.

To see why this is the inverse, suppose the marked up-step is
at position $m$. The pairs open after $m$ steps are nested,
with the marked step opening the innermost pair. All other pairs
lie entirely in one of three places, either before the first
endpoint, between consecutive endpoints, or after the last endpoint. These portions are
therefore Dyck paths relative to their starting heights.
Reversing the open pairs leaves these portions intact and makes
the reversed steps precisely the unmatched steps of the resulting
balanced path. Its last unmatched down-step is at position $m$.
Conversely, in the forward construction the pairs open just after
the marked step are precisely the pairs formed by the changed steps.

For $0\le i\le 2t$, each pair of $U$ open after $i$ steps
contributes one to $H_U(i)$. At the same two positions in $P$
the contribution to $H_P(i)$ is either one or minus one,
according to whether the pair was left unchanged or reversed.
Pairs that either have already closed or have not yet opened contribute
zero to both heights. Hence $|H_P(i)|\le H_U(i)$.

If $|P|\in\mathcal U$, the corresponding Dyck path $U$ lies
weakly above $|P|$ and therefore belongs to $\mathcal U$.
Each such $U$ has $t$ up-steps, and there are therefore $t+1$ choices
for the position of the unique mark. The bijection thus gives the stated bound.
Counting all balanced paths in the same way gives
$(t+1)\mathrm{Cat}_t=\binom{2t}t$.

We now assume that $\mathcal U$ is nonempty and equality holds.
The injection into the $(t+1)|\mathcal U|$ marked Dyck paths is then
surjective. Thus for every $U\in\mathcal U$ and every mark, the balanced path
$P$ obtained by the inverse construction must satisfy
$|P|\in\mathcal U$. An excursion of $U$ is the part between two
consecutive visits to $0$. If an excursion reaches height $2$,
then we consider the mark on its first step. Only the outer pair of
this excursion is open just after the mark. The interior heights
$h$ of the excursion become $|h-2|$ in $|P|$. Since $h\ge1$,
none increases and at least one decreases. All other heights
are unchanged.

Repeating this operation decreases the sum of the heights until
we reach the balanced path $(\up\ddn)^t$. This path lies weakly below
every member of $\Dy_t$. The hypothesis on $\mathcal U$ now gives
$\mathcal U=\Dy_t$. Both the empty and the full family attain
equality, as asserted.
\end{proof}

\subsection{A joint bound on the numbers of red and blue paths}

We fix an integer $p$ with $0\le p\le k$ and let $q=k-p$. We now bound the numbers $r_p$ and
$b_p$ of red and blue paths whose distinguished down-step occurs
at position $2p+1$. The comparison paths allow us to count both
families in the same table.

In the comparison array at $p$, the entry in row $U\in\Dy_p$ and
column $V\in\Dy_q$ is the path $U\,\ddn\,(-V)$. Each column fixes
the suffix $\ddn\,(-V)$ of the red paths we wish to count, and
each row fixes the prefix $U\,\ddn$ of the blue paths. We apply Lemma~\ref{fold-count}
to bound the number of red paths in each column and the number
of blue paths in each row. Since no entry can have both colors,
the two bounds together account for at most $\mathrm{Cat}_p\mathrm{Cat}_q$ entries.

\begin{lemma}\label{cut-bound}
For every $p,q\ge0$ with $p+q=k$, the numbers $r_p,b_p$ satisfy
\begin{equation}\label{cut}
                    \frac{2r_p}{p+1}+\frac{2b_p}{q+1}\le \mathrm{Cat}_p\mathrm{Cat}_q .
\end{equation}
Moreover, $r_0=b_k=0$. If equality holds in~\eqref{cut}, then all
comparison paths at $p$ have the same color. In that case the
two counts are either
\[
           (r_p,b_p)=\left(\frac{p+1}{2}\mathrm{Cat}_p\mathrm{Cat}_q,0\right)
  \quad\text{or}\quad
           (r_p,b_p)=\left(0,\frac{q+1}{2}\mathrm{Cat}_p\mathrm{Cat}_q\right).
\]
\end{lemma}

\begin{proof}
We first show that two red paths counted at $p$ cannot have
complementary prefixes, even if their suffixes are different.
In a suffix $\ddn\,(-V)$ all the heights, measured from its
starting point, are strictly negative after the first step.
For $1\le i\le q$, by the time we reach the $i$th up-step of this suffix, there have been at least $i+1$
down-steps. The position of that up-step within
the suffix is at least $2i+1$.

If the two prefixes were complementary, then their sets of up-steps
would be disjoint. Since both $2i-1$ and $2i$ precede $2i+1$,
we can use left shifts within the suffixes to move the
up-steps of the first suffix to $1,3,\ldots,2q-1$ and those
of the second to $2,4,\ldots,2q$.
The resulting sets would be disjoint and both would be red.
For $p=0$ the empty prefix is its own complement. The same
argument applied to two copies of one red path shows that
$r_0=0$.

For a fixed $V\in\Dy_q$, we denote by $\mathcal U_V$ the family
of all $U\in\Dy_p$ for which $U\,\ddn\,(-V)$ is red.
We now allow the first path $P$ to be any member of $\mathcal B_p$.
We denote the number of red paths $P\,\ddn\,(-V)$ by $r(V)$.
If $U\in\mathcal U_V$ and $U'\in\Dy_p$ lies weakly above $U$,
then $U'\,\ddn\,(-V)$ lies weakly above the red path
$U\,\ddn\,(-V)$ and is therefore red. Thus $U'\in\mathcal U_V$.
For each of these $r(V)$ balanced paths we have
$|P|\in\mathcal U_V$. Its reflection $-P$ also has absolute
value in $\mathcal U_V$. When $p>0$, the preceding argument
shows that these $r(V)$ pairs of balanced paths are disjoint. Thus
by Lemma~\ref{fold-count} we obtain
$2r(V)\le(p+1)|\mathcal U_V|$.
This also holds for $p=0$, since then $r(V)=0$. Equality
requires the column of comparison paths to be either entirely
red or without a red entry. Here and below a column without a
red entry may still contain blue or uncolored entries.

For a path $P$ representing a vertex of $O_k$, when we reverse
the order of the ground set, the height after $i$ steps becomes
$H_P(2k+1)-H_P(2k+1-i)=-1-H_P(2k+1-i)$. Thus a path first reaches height
$-1$ at time $2p+1$ precisely when the reversed path last visits
height $0$ at time $2q$. Moreover, every right shift in the given
order is a left shift in the reversed order. We can therefore apply
the column argument to the blue family in the reversed order. We
obtain $b_k=0$. For each $U\in\Dy_p$, the number of blue paths of the
form $U\,\ddn\,Q$ is at most $(q+1)/2$ times the number of blue
entries in row $U$. Equality requires that either every entry in this
row is blue or none is blue.

If $R$ and $B$ are the respective numbers of red and blue entries
of the comparison array, then the sums of the column and row
inequalities give
\[
              \frac{2r_p}{p+1}\le R,\qquad
              \frac{2b_p}{q+1}\le B,\qquad R+B\le \mathrm{Cat}_p\mathrm{Cat}_q .
\]
This proves~\eqref{cut}. At equality every entry is colored,
every column containing a red entry is entirely red, and every row
containing a blue entry is entirely blue. A red column and a blue row
would have a common entry. Hence all entries have the same
color. The equalities in the last display give the two possible
values of $(r_p,b_p)$.
\end{proof}

\subsection{Proof of Theorem~\ref{odd-main}}

Since shifting preserves the sizes of both color classes,
it suffices to prove the upper bound for shifted partial two-colorings.

We have $|\Rfam\cup\Bfam|=\sum\limits_{p=0}^k(r_p+b_p)$. Thus if a shifted
partial two-coloring $(\Rfam,\Bfam)$ attains each of the $k+1$
upper bounds on $r_p+b_p$ derived below from Lemma~\ref{cut-bound},
then $|\Rfam\cup\Bfam|=\alpha_2(O_k)$.

\begin{proof}
We fix an integer $p$ with $0\le p\le k$ and let $q=k-p$.
By Lemma~\ref{cut-bound} we have
\[
 r_p+b_p\le
 \max\{p+1,q+1\}\left(\frac{r_p}{p+1}+\frac{b_p}{q+1}\right)
 \le\frac{\mathrm{Cat}_p\mathrm{Cat}_q}{2}\max\{p+1,q+1\}.
\]

For arbitrary nonnegative integers $a,b$ with $a+b=k-1$,
we use the construction of Section~\ref{two-blocks}. The points of $A$ come
first, followed by $z$ and then the points of $B$. A $k$-set belongs
to the majority on $A$ precisely when its path is above $0$ at the
odd
time $2a+1$. If $p\le a$, then a path with last zero at $2p$ is
already below $0$ at time $2a+1$. Thus $r_p=0$.

If $p>a$, then time $2a+1$ is in the prefix of length $2p$.
Exactly one of $P$ and $-P$ has positive height at this time,
since the height cannot be zero at an odd time. Half of the
$\binom{2p}p$ prefixes therefore give red paths, and for each
one all $\mathrm{Cat}_q$ suffixes are possible. In the reversed order $B$ is the first block and
the first visit to $-1$ at step $2p+1$ corresponds to the last
departure from $0$ at step $2q+1$. Thus $b_p>0$ precisely when $q>b$,
equivalently when $p\le a$. In summary, for this coloring
\begin{equation}\label{counts}
 (r_p,b_p)=
 \begin{cases}
 (0,(q+1)\mathrm{Cat}_p\mathrm{Cat}_q/2),&0\le p\le a,\\
 ((p+1)\mathrm{Cat}_p\mathrm{Cat}_q/2,0),&a<p\le k .
 \end{cases}
\end{equation}
Figure~\ref{fig:array-colors} illustrates~\eqref{counts}
for $k=6$, $a=2$ and $b=3$. The last blue position is $2$ and
the first red position is $3$.
\begin{figure}[htbp]
\centering
\begin{tikzpicture}[x=1.26cm,y=.75cm]
\node[left] at (-.5,1) {$p$};
\node[left] at (-.5,0) {Color of the array};
\foreach \i in {0,...,6}{
 \node at (\i,1) {$\i$};
 \ifnum\i<3
 \node[fill=blue!10,minimum width=1.2cm] at (\i,0) {blue};
 \else
 \node[fill=red!10,minimum width=1.2cm] at (\i,0) {red};
 \fi}
\draw[thick] (2.5,-.6)--(2.5,1.5);
\end{tikzpicture}
\caption{Array colors for $k=6$.}
\label{fig:array-colors}
\end{figure}

When $a=\lfloor(k-1)/2\rfloor$, we have $q\ge p$ in the first
range and $p\ge q$ in the second. Hence the bound on $r_p+b_p$
is attained for every $p$. Each colored vertex is counted once.
The number of uncolored vertices of this coloring is $h(a)h(b)$,
as calculated in Section~\ref{two-blocks}. This proves the theorem.
\end{proof}

The same proof determines the optimum when the two colors have
different weights. For each integer $a$ with $0\le a<k$, we fix
a $(2a+1)$-subset of $[2k+1]$. We denote the number of vertices
of $O_k$ having a majority on this subset by $M_a$. Thus
\[
         M_a=\sum\limits_{i=a+1}^{\min\{k,2a+1\}}
                   \binom{2a+1}{i}\binom{2k-2a}{k-i}.
\]

\begin{corollary}\label{weighted-odd}
For any two nonnegative real weights $\lambda,\mu$, we consider
all partial two-colorings $(\Rfam,\Bfam)$ of $O_k$. The maximum
value of $\lambda|\Rfam|+\mu|\Bfam|$ is
\[
                   \max\limits_{0\le a<k}
                         \{\lambda M_a+\mu M_{k-1-a}\}.
\]
Moreover, if both weights are nonzero, then every
shifted partial two-coloring attaining this maximum gives equality
in~\eqref{cut} for every integer $p$ with $0\le p\le k$.
\end{corollary}
\begin{proof}
We fix an integer $p$ with $0<p<k$ and let $q=k-p$. We multiply~\eqref{cut} by
$\tfrac12\max\{\lambda(p+1),\mu(q+1)\}$. The coefficients
of $r_p$ and $b_p$ are then at least $\lambda$ and $\mu$,
respectively, so
\[
 \lambda r_p+\mu b_p\le
              \tfrac12 \mathrm{Cat}_p\mathrm{Cat}_q\max\{\lambda(p+1),\mu(q+1)\}.
\]
At $p=0$ we have $r_0=0$, so the bound is
$\mu(k+1)\mathrm{Cat}_k/2$. At $p=k$ we have $b_k=0$, giving
$\lambda(k+1)\mathrm{Cat}_k/2$. For the interior positions we choose
$a$ to be the largest $p$ with
$\mu(k-p+1)\ge\lambda(p+1)$. If no such $p$ exists, we let $a=0$.
Since the left side is nonincreasing and the right side is
nondecreasing, the maximum in the preceding inequality is $\mu(q+1)$
for $1\le p\le a$ and $\lambda(p+1)$ for $a<p<k$. By~\eqref{counts},
the coloring with red and blue classes of sizes $M_a$ and
$M_{k-1-a}$, respectively, attains the upper bound at every position,
including the endpoints.

To prove the second assertion, suppose that both
weights are positive. For any shifted partial two-coloring we have
$\lambda|\Rfam|+\mu|\Bfam|=\sum\limits_{p=0}^k(\lambda r_p+\mu b_p)$.
Since the coloring just described attains all $k+1$ upper bounds
simultaneously, their sum is the maximum total weight. Thus every
optimal shifted coloring must attain each of the $k+1$ bounds.
Indeed, a strict inequality for even one summand would make the
total weight smaller than this maximum.

For an interior position $p$, the multiplier of~\eqref{cut} is
positive. Hence strict inequality in~\eqref{cut} would give strict
inequality in the bound on $\lambda r_p+\mu b_p$. The same holds
at the endpoints since $r_0=b_k=0$ and both weights are positive.
Thus equality holds in~\eqref{cut} at every position.
\end{proof}

\section{All pairs $(\Rfam,\Bfam)$ maximizing $\lambda|\Rfam|+\mu|\Bfam|$}\label{odd-equality}

We fix positive weights $\lambda$ and $\mu$. Two ordered pairs
$(\Rfam,\Bfam)$ and $(\Rfam',\Bfam')$ are equivalent if an
automorphism of $O_k$ maps $(\Rfam,\Bfam)$ to $(\Rfam',\Bfam')$.
For $k\ge2$, even when the sizes of the two color
classes are fixed, maximizing pairs need not be equivalent.
We shall see how this follows from the freedom to choose one
member of each complementary pair on the even block.

We first determine which choices of $a$ give the
maximum in Corollary~\ref{weighted-odd}. Let $f$ be the function
on $\{0,\ldots,k-1\}$ defined by
$f(a)=\lambda M_a+\mu M_{k-1-a}$.
We fix an integer $p$ with $1\le p<k$ and compare the partial colorings
in~\eqref{counts} for $a=p-1$ and $a=p$. The numbers of red and
blue paths agree at every position except $p$. At that position
the first coloring gives only red paths and the second only blue
paths. Hence
\[
 f(p)-f(p-1)=\frac{\mathrm{Cat}_p\mathrm{Cat}_{k-p}}{2}
 \bigl(\mu(k-p+1)-\lambda(p+1)\bigr).
\]
As $p$ increases, the expression in parentheses decreases strictly.
If $\mu(k-p+1)=\lambda(p+1)$ for some integer $p$ with $1\le p<k$,
then $f$ attains its maximum precisely at $p-1$ and $p$.
Otherwise $f$ attains its maximum at a unique integer.

For each value of $a$ maximizing $f$, the following theorem
describes all partial two-colorings $(\Rfam,\Bfam)$ of $O_k$
with $|\Rfam|=M_a$ and $|\Bfam|=M_{k-1-a}$. It also shows that
every partial two-coloring maximizing $\lambda|\Rfam|+\mu|\Bfam|$
arises in this way.

\begin{theorem}\label{selectors}
Let $\lambda$ and $\mu$ be positive real numbers. A partial
two-coloring $(\Rfam,\Bfam)$ of $O_k$ maximizes
$\lambda|\Rfam|+\mu|\Bfam|$ if and only if there are nonnegative
integers $a,b$ with $a+b=k-1$ for which $\lambda M_a+\mu M_b$
attains the maximum in Corollary~\ref{weighted-odd} and at least
one of the following two descriptions holds.

\begin{enumerate}
\item There is a partition of $[2k+1]$ into $A$ and $B'$ with
$|A|=2a+1$ and $|B'|=2b+2$ and a maximum independent set $\Sel$
of $K(2b+2,b+1)$ on $B'$ such that
\begin{align*}
 \Rfam&=\{S\in\tbinom{[2k+1]}k:|S\cap A|\ge a+1\},\\
 \Bfam&=\{S\in\tbinom{[2k+1]}k:|S\cap B'|\ge b+2\}
       \ \cup\ \{S\in\tbinom{[2k+1]}k:S\cap B'\in\Sel\}.
\end{align*}
\item There is a partition of $[2k+1]$ into $A'$ and $B$ with
$|A'|=2a+2$ and $|B|=2b+1$ and a maximum independent set $\Sel$
of $K(2a+2,a+1)$ on $A'$ such that
\begin{align*}
 \Rfam&=\{S\in\tbinom{[2k+1]}k:|S\cap A'|\ge a+2\}
       \ \cup\ \{S\in\tbinom{[2k+1]}k:S\cap A'\in\Sel\},\\
 \Bfam&=\{S\in\tbinom{[2k+1]}k:|S\cap B|\ge b+1\}.
\end{align*}
\end{enumerate}
In both cases $|\Rfam|=M_a$ and $|\Bfam|=M_b$.
For equal positive weights, the possible pairs $a,b$ are exactly
those satisfying $a+b=k-1$ and $|a-b|\le1$.
\end{theorem}

\paragraph{Outline of the proof.}
We first verify that both constructions give maximizing pairs.
The main task is to show that they give all such pairs.

Shifting preserves the sizes of both color classes and hence
the weighted sum. For a shifted maximizing pair, equality
in~\eqref{cut} at every position restricts the possible sizes
of the two color classes to the pairs found above. To determine the
families themselves, we examine the two consecutive positions
where the comparison arrays change from blue to red. They give
two selections on blocks that have exactly one point in common.
If a member of each selection contained this point, their union
would be a $k$-set belonging to both color classes. Thus one
selection avoids the common point, which gives the odd block
in the theorem.

Finally, we show that if the pair obtained after a single shift
has one of the two descriptions in the theorem, then so does the
pair before the shift. The partition may change, and we may pass
from one item of the theorem to the other.

\subsection{Proof of Theorem~\ref{selectors}}

\subsubsection{The two constructions give maximizing pairs}

In item~1, a red set has at most $b$ points in $B'$,
whereas a blue set has at least $b+1$. The two families are
therefore disjoint. Since each red set contains at least $a+1$
of the $2a+1$ points of $A$, any two red sets have at least one
point of $A$ in common. If two blue sets $S$ and $T$ were disjoint,
then $S\cap B'$ and $T\cap B'$ would be complementary $(b+1)$-subsets
of $B'$, both belonging to $\Sel$. This contradicts the definition
of a selection.

For each $(b+1)$-subset $T$ of $B'$, exactly $\binom{2a+1}a$
$k$-sets $S$ satisfy $S\cap B'=T$, since the remaining $a$ points
are chosen from $A$. As $\Sel$ contains one member of each
complementary pair, the number of blue sets is independent of
$\Sel$. In particular, if $\Sel$ consists of all $(b+1)$-subsets
of $B'$ avoiding a fixed point $z\in B'$, the blue sets are precisely
the $k$-sets containing at least $b+1$ points of $B'-\{z\}$.
Thus $|\Rfam|=M_a$ and $|\Bfam|=M_b$. In item~2 the same
argument applies to the selection on $A'$, with the roles of the
red and blue families reversed. In either case the weighted sum
is $\lambda M_a+\mu M_b$, which proves sufficiency.

\subsubsection{The first red position and the last blue position}

We now prove the converse. Let $(\Rfam,\Bfam)$ be a shifted
partial two-coloring maximizing $\lambda|\Rfam|+\mu|\Bfam|$.
Since both weights are positive, Corollary~\ref{weighted-odd}
gives equality in~\eqref{cut} at every position. By
Lemma~\ref{cut-bound}, each comparison array is either entirely red or
entirely blue. We assign to each position the color shared by
all entries of its comparison array.

Every entry in the comparison array at position $0$ is blue,
and every entry in the comparison array at position $k$ is red.
For the interior positions, the difference
$\lambda(p+1)-\mu(k-p+1)$ increases strictly with $p$.
Let $t$ be the first position with a red comparison array.
Then $1\le t\le k$. The comparison arrays at positions
$0,\ldots,t-1$ are entirely blue, and those at positions
$t,\ldots,k$ are entirely red. With $a=t-1$ and $b=k-t$, the
counts agree with~\eqref{counts}. In particular,
$|\Rfam|=M_{t-1}$ and $|\Bfam|=M_{k-t}$.

When $\lambda=\mu$, the comparison array at position $p$ is
entirely blue if $p<k/2$ and entirely red if $p>k/2$.
If $k$ is even, the array at position $k/2$ may be either
entirely blue or entirely red.
Thus $|a-b|\le1$. Conversely, for each such pair $a,b$ the coloring
in~\eqref{counts} attains the upper bound on $r_p+b_p$ for every $p$.

We consider the two consecutive positions $t-1$ and $t$.
For a path counted by $r_t$, we identify its prefix of length $2t$
with the $t$-subset of $L=\{1,\ldots,2t\}$ indexing the up-steps in
that prefix. By the first argument in Lemma~\ref{cut-bound}, at most
one member of each complementary pair of $t$-subsets can occur as
such a prefix, even if we allow different suffixes. There are
$\mathrm{Cat}_{k-t}$ possible suffixes for each prefix. Since
$r_t=\tfrac12\binom{2t}t \mathrm{Cat}_{k-t}$,
exactly one prefix of every pair occurs, and each occurs with
every possible suffix. Indeed, omitting even one suffix for a
chosen prefix would make the count strictly smaller, since its
complement cannot occur with any suffix.

The suffix with all $k-t$ up-steps at the end is admissible:
it descends $k-t+1$ times and then rises to $-1$ without
returning to $0$. Thus for each selected prefix $I$, the set
formed by $I$ and the last $k-t$ points is red. Every $k$-set
containing $I$ is obtained from this set by moving some of the
last $k-t$ points to earlier vacant positions. Thus \emph{every
$k$-set containing $I$ is red}. Reversing the order and considering
the last blue position $t-1$ gives the analogous conclusion
for the blue family. On $J=\{2t,\ldots,2k+1\}$ we obtain a selection
of $(k-t+1)$-sets. Every $k$-set containing a member of this
selection is blue.

The two even sets $L$ and $J$ have just the point $2t$ in
common. If a member of the selection on $L$ and a member of the
selection on $J$ both contained $2t$, their union would have size
$t+(k-t+1)-1=k$. This union would be both red and blue.
Consequently one of the two selections avoids $2t$ entirely.
Suppose first that the red selection avoids $2t$. Of any two
complementary $t$-subsets of $L$, the
one avoiding $2t$ must be selected. Let $A=L-\{2t\}$.
Thus every $t$-subset of $A$ is selected. The $k$-sets containing at
least one of these $t$-subsets form the
majority on $A$. There are $M_{t-1}$ of them, so they exhaust
the red family. We now take $B'=J$ and recall that $b=k-t$.
Every vertex outside the red family has at least $b+1$ points
in $B'$. Let $\Sel$ be the selection on $B'$. Every $k$-set $S$
with $S\cap B'\in\Sel$ is blue.

Now suppose that $T=S\cap B'$ has size $b+1$ and $T\notin\Sel$.
Then $B'-T\in\Sel$. Since $|S\cap A|=a$, we can choose $a$ points
of $A-S$ and adjoin them to $B'-T$ to obtain a blue set disjoint
from $S$. Thus $S$ cannot be blue. The only other possible blue sets
are those with at least $b+2$ points in $B'$. Since the blue
family has size $M_b$, the count following Theorem~\ref{selectors}
shows that all these sets are blue. This gives item~1 of
Theorem~\ref{selectors}.

If the blue selection avoids $2t$, the same argument with
$B=J-\{2t\}$ and $A'=L$ gives item~2 of Theorem~\ref{selectors}.
Indeed, the $k$-sets containing at least $b+1$ points of $B$
exhaust the blue family. The red family consists of all $k$-sets
containing at least $a+2$ points of $A'$ and all $k$-sets $S$
for which $S\cap A'$ belongs to the selection on $A'$.

\subsubsection{Reversing one shift}

We now examine a single simultaneous shift. Suppose that after the
shift the coloring has the form described in Theorem~\ref{selectors}.
We give the argument for item~1 of Theorem~\ref{selectors}. For item~2,
the same argument applies with the roles of red and blue reversed
and with $B,A'$ in place of $A,B'$, respectively. Let $x$ be
the point toward which the red family was shifted and let $y$ be the
point toward which the blue family was shifted.

For a set $W$ avoiding $x,y$ we abbreviate $W\cup\{x\}$ to
$W+x$, and similarly for $y$. For each such $W$ of size $k-1$,
the sets $W+x$ and $W+y$ form a pair. Only sets in such pairs can
change color under the shift. If exactly one member of the pair is
red after the shift, then that member is $W+x$. Before the shift
either member could have been red. We call this a \emph{choice for
red at $W$}. We say that the choice is reversed if $W+y$ was red
before the shift and unchanged otherwise. We define a \emph{choice
for blue at $W$} analogously, with $x$ and $y$ interchanged. If both
members belong to a given color class after the shift, then both
belonged to that class before the shift. The same holds if neither
member belongs to the class.

Two observations will be used repeatedly.
\begin{enumerate}
\item If $W,W'$ are disjoint and there is a choice for red at
each of them, then either both choices are reversed or both are
left unchanged. Otherwise the red family before the shift would
contain two disjoint sets, one using $x$ and the other using $y$.
The same assertion holds for blue.
\item If there is a choice for each color at $W$, then either both
choices are reversed or both are unchanged. Otherwise one member of
the pair would have belonged to both color classes before the shift.
\end{enumerate}

We will also use the following elementary fact. In a ground set of
size $2m+1$, the complement of the union of two $m$-sets differing in
one point is an $m$-set disjoint from both. Any two
$m$-sets can be joined by a sequence of one-point exchanges.
For $m=0$ there is only one set to consider.

\paragraph{Both points belong to $A$.}
The two members of each pair have the same number of points in
$A$ and contain exactly the same points of $B'$. Thus the shift leaves both color
classes unchanged.

\paragraph{Both points belong to $B'$.}
The two members of each pair have the same number of points in $A$,
so the shift leaves the red family unchanged. For a pair indexed by
$W$, let $I=W\cap A$
and $T=W\cap B'$. Thus $W=I\cup T$ and $T$ avoids $x,y$.
There is a choice for blue precisely when $|I|=a$, $|T|=b$,
and exactly one of $T+x,T+y$ is selected. With
$T'=B'-(T\cup\{x,y\})$, the complements in $B'$
of $T+x$ and $T+y$ are $T'+y$ and $T'+x$, respectively. Thus there
is a choice for blue at $I\cup T'$ as well.

For fixed $T$, two $a$-sets $I_1,I_2$ differing in one point
admit an $a$-subset $I_3$ of $A$ disjoint from both. The choice at
$I_3\cup T'$ must agree with the choices at $I_1\cup T$ and $I_2\cup
T$. Since one-point exchanges connect all $a$-subsets of $A$, the
choice at $I\cup T$ is independent of $I$. By taking disjoint
$a$-subsets of $A$ we see that the choices corresponding to $T$ and
$T'$ also agree. Reversing both choices preserves the condition that
exactly one member of each complementary pair of $(b+1)$-subsets
of $B'$ is selected. Thus the
blue family before the shift is also determined by a selection on
$B'$.

\paragraph{One point belongs to each block.}
Necessarily $x\in A$ and $y\in B'$. Indeed, for a set $W$
consisting of $a$ other points of $A$ and $b$ other points of
$B'$, exactly one of $W+x$ and $W+y$ is red, namely the set obtained
by adding the point of $A$. Since this red set must be $W+x$
after the shift, we have $x\in A$ and $y\in B'$.

Let $A_0=A-\{x\}$ and $B_0'=B'-\{y\}$, so
$|A_0|=2a$ and $|B_0'|=2b+1$. For each pair, let
$I=W\cap A_0$ and $T=W\cap B_0'$. There is a choice for red
at $W=I\cup T$ precisely when $|I|=a$ and $|T|=b$.
For fixed $I$, if two $b$-subsets $T_1,T_2$ of $B_0'$ differ
in one point, then there is a $b$-subset $T_3$ of $B_0'$ disjoint
from both. The choice at
$(A_0-I)\cup T_3$ agrees with both choices at
$I\cup T_1$ and $I\cup T_2$. Thus the choice for red depends only on
$I$, since one-point exchanges connect all $b$-subsets
of $B_0'$. For disjoint $b$-subsets $T,T'$ of $B_0'$, the sets
$I\cup T$ and $(A_0-I)\cup T'$ are disjoint. Hence the choices for
red corresponding to $I$ and $A_0-I$ agree. For $b=0$ both
$T$ and $T'$ are empty, and the same argument applies.

There are two possibilities for the blue selection.

\smallskip
\noindent\emph{Some member of $\Sel$ contains $y$.}
We fix a $b$-subset $T$ of $B_0'$ with $T+y\in\Sel$.
For each $I\in\binom{A_0}a$ the pair at $I\cup T$ has both a red
and a blue choice. Since $B_0'-T$ is the complement of $T+y$
in $B'$, we have $B_0'-T\notin\Sel$.
Suppose first that $a\ge1$. For each $(a-1)$-subset $I'$ of
$A_0$ there is also a blue choice at $I'\cup(B_0'-T)$.
Indeed, adding $x$ gives a set whose intersection with $B'$ is
$B_0'-T$, whereas adding $y$ gives a set with $b+2$ points in $B'$.

If two $a$-subsets $I_1,I_2$ of $A_0$ differ in one point, then the complement of their
union in $A_0$ has size $a-1$. Let $I'=A_0-(I_1\cup I_2)$. Then the
set $I'\cup(B_0'-T)$ is disjoint from both $I_1\cup T$ and $I_2\cup
T$. Hence the choices for blue at these three sets agree. At each of
the latter two sets the choices for red and blue agree as well. Since
one-point exchanges connect all $a$-subsets of $A_0$, either every
choice for red is reversed or every choice for red is unchanged. For
$a=0$ the only possible $I$ is the empty set, so the same conclusion
holds.

To see that this accounts for all choices for blue, let
$U=W\cap B_0'$. If $|U|=b$, there is a choice for blue precisely
when $U+y\in\Sel$. If $|U|=b+1$, there is a choice for blue
precisely when $U\notin\Sel$. In the latter case $B'-U\in\Sel$,
so $U=B_0'-T$ for some $T$ with $T+y\in\Sel$. The choice at
$I'\cup U$ agrees with the choice at $I\cup T$ for any $a$-subset
$I$ of $A_0-I'$. For every other value of $|U|$, either both
members of the pair are blue or neither is blue.
Thus either the shift leaves both color
classes unchanged or it interchanges $x$ and $y$ in every set of
both color classes.

\smallskip
\noindent\emph{No member of $\Sel$ contains $y$.}
In this case $\Sel$ consists of all $(b+1)$-subsets of $B_0'$.
Thus a $k$-set is blue precisely when it contains at least $b+1$
points of $B_0'$. Since
neither $x$ nor $y$ belongs to $B_0'$, the shift leaves this family
unchanged. The complementary block $A'=A\cup\{y\}$ has size $2a+2$.
The shift preserves $|S\cap A'|$ for each set $S$ that moves. Hence
both before and after the shift every $k$-set with at least $a+2$
points in $A'$ is red and no $k$-set with at most $a$ points in $A'$
is red.

It remains to determine which $k$-sets $S$ with $|S\cap A'|=a+1$
were red before the shift. Let $T$ be an $(a+1)$-subset of $A'$.
If $T$ contains neither $x$ nor $y$, every $k$-set $S$ with
$S\cap A'=T$ was red. If $T$ contains both points, no such set
was red. These two cases correspond to complementary subsets of $A'$.

For each $a$-subset $I$ of $A_0$, the choice for red depends only
on $I$. Thus for exactly one of $T=I+x$ and $T=I+y$, every
$k$-set $S$ with $S\cap A'=T$ was red, and for the other none was
red. Since the choices for $I$ and $A_0-I$ agree, the same holds
for the complementary sets $I+x$ and $(A_0-I)+y$. Consequently
the sets $S\cap A'$ of size $a+1$ obtained from the red sets $S$
before the shift form a selection on $A'$.

In all cases the coloring before the shift has the required
form. Each shift preserves the sizes of both color classes, so
the weighted sum before the shift is still $\lambda M_a+\mu M_b$.
Applying this argument successively, from the last shift back
to the first, proves Theorem~\ref{selectors}.\hfill$\square$

\paragraph{Equivalence of maximizing pairs.}
For $k\ge2$, each choice of $a,b$ in Theorem~\ref{selectors}
gives at least two inequivalent pairs with the same color class sizes.
Suppose that $b\ge1$. In item~1 we fix $A,B'$ and a point
$z\in B'$. The $k$-sets outside $\Rfam\cup\Bfam$ are precisely
the unions of an $a$-subset of $A$ and a $(b+1)$-subset of $B'$
that does not belong to $\Sel$.

If $\Sel$ consists of all $(b+1)$-subsets of $B'$ avoiding $z$,
these $k$-sets all contain $z$. If $\Sel$ consists of all those
containing $z$, they have no common point, since $|A|>a$ and
$|B'-\{z\}|>b+1$. Every automorphism of $O_k$ is induced by a
permutation of $[2k+1]$, so the two pairs are not equivalent.
If $b=0$, then $a=k-1\ge1$ and the same argument applies to
item~2 with $z\in A'$.

\paragraph{The conjectures for $O_k$.}
For equal weights, the pairs $a,b$ in Theorem~\ref{selectors}
are balanced. Since the order of the two classes does not affect
their union, item~1 gives every maximum $2$-colorable family
$\mathcal F$ in $O_k$. The description of the sets outside
$\mathcal F$ above gives exactly the families in~\eqref{holes}.
Together with Theorem~\ref{odd-main}, this proves
Conjecture~\ref{drop-conj} for $j=2$.

The construction in Section~\ref{two-blocks} proves
Conjecture~\ref{size} in this case. For Conjecture~\ref{structure},
the red class is $\Maj(\ind_A)$ and the blue class consists of
$\Maj(\ind_{B'})$ together with the $k$-sets $S$ for which
$S\cap B'\in\Sel$. These additional sets form an intersecting
family of ties for $\ind_{B'}$.

\paragraph{Connectedness.}
For $k\ge3$, every maximum $2$-colorable family in $O_k$ induces
a connected subgraph. Indeed, $a,b\ge1$ and $b+2\le k\le |B'|$.
Starting from any blue set, we can replace its points in $A$
one at a time by unused points of $B'$. Each resulting set is
blue. All $k$-subsets of $B'$ are blue and any two can be joined
by one-point exchanges within $B'$. In each exchange the union
of the two sets has size $k+1$ and contains at most $a$ points
of $A$. Its complement is therefore a common red neighbor.
Finally, the complement of each red set contains at least $b+2$
points of $B'$ and hence contains a blue $k$-set.

\paragraph{The necessity of ties.}
For every $k\ge4$, some maximum $2$-colorable family in $O_k$
cannot be expressed as a union of fewer than four strict weighted
majorities. To construct such a family, we use
item~1 of Theorem~\ref{selectors} with $\lambda=\mu=1$ and $a\le b$.
Since $k\ge4$, we have $b\ge2$.

For $k=4$, let $A=\{1,2,3\}$ and $B'=[9]-A$. We start with
the triples $\{4,5,6\}$, $\{4,7,8\}$, $\{5,7,9\}$ and
$\{6,8,9\}$. For larger $k$, we give six points of $B'$ the
same labels and partition the remaining points into $b-2$ pairs.
From each pair we add one point to the first two triples and
the other to the last two. In either case the four resulting
$(b+1)$-sets $T_1,\ldots,T_4$ intersect pairwise, so we may
include all four in $\Sel$ and select one member of each
remaining complementary pair.

Let $\mathcal F$ be the resulting family. We fix an $a$-subset
$I$ of $A$. For each $i\in[4]$, let
$S_i=I\cup T_i$ and $S_i'=I\cup(B'-T_i)$. Then $S_i\in\mathcal F$
and $S_i'\notin\mathcal F$. Since each point of $B'$ belongs
to exactly two of the four sets $T_i$, for every permutation
$i,j,\ell,m$ of $[4]$ we have
\[
 \ind_{S_i}+\ind_{S_j}=\ind_{S_\ell'}+\ind_{S_m'}.
\]
If a strict weighted majority $\Maj(w)$ contains both $S_i$ and
$S_j$, then $w(S_\ell')+w(S_m')=w(S_i)+w(S_j)>w([2k+1])$.
Thus $\Maj(w)$ contains at least one of $S_\ell'$ and $S_m'$.
Consequently each strict weighted majority contained in
$\mathcal F$ covers at most one of $S_1,\ldots,S_4$.

\section{Fractional covers by induced $j$-colorable subgraphs}\label{sec:smallest-fb}

For $n\ge2k$, the Kneser graph $K(n,k)$ is vertex-transitive.
Hence its fractional chromatic number satisfies
$\chi_f(K(n,k))=\binom nk/\alpha_1(K(n,k))$. Thus the assertion
of the Erd\H{o}s--Ko--Rado theorem concerning the size of a
maximum intersecting family is equivalent to
$\chi_f(K(n,k))=n/k$.

The definition of $K(n,k)$ gives an $(n,k)$-coloring and thus
$\chi_f(K(n,k))\leq n/k$. For the lower bound
$\chi_f(K(n,k))\geq n/k$, one may use the circulant graph
$C(n,k)$ from Katona's proof~\cite{Katona}, an $n$-vertex
subgraph with $\chi_f(C(n,k))=n/k$.
Katona's simple proof is among those selected for
\emph{Proofs from THE BOOK}~\cite{AZ}. In the formulation of
Godsil and Royle~\cite[Corollary~7.7.3 and Theorem~7.8.1]{GR},
Katona's averaging is implicit in the formula for the fractional
chromatic number of a vertex-transitive graph. We refer to Godsil
and Meagher~\cite[Sections~2.14 and~16.2]{GM} for more details.

One may wonder whether a similarly elegant proof can be given
for $\alpha_2(K(n,k))$ or, more generally, for $\alpha_j(K(n,k))$.
For a positive integer $j$, let $\mathcal P_j$ be the
class of graphs that can be colored with at most $j$ colors.
We use the notion of fractional $\mathcal P$-coloring of
Mih\'ok, Tuza and Voigt~\cite{MTV} with $\mathcal P=\mathcal P_j$.

For a graph $G$, we assign a nonnegative weight to each induced
$j$-colorable subgraph of $G$. For each vertex $v$, we require
that the sum of the weights of the subgraphs containing $v$ be
at least $1$. We denote the minimum total weight by $\chi_{f,j}(G)$,
the \emph{fractional $\mathcal P_j$-chromatic number} of $G$.
In particular, $\chi_{f,1}(G)=\chi_f(G)$. For $j=2$ we cover
the vertices by induced bipartite subgraphs. This case also
arises in the study of signed graphs when all edges are
negative~\cite{KNWYZZ,NPPZ}.

\subsection{A sufficient condition for $\chi_{f,j}(G-v)<\chi_{f,j}(G)$}

For any nonempty graph $G$, each induced $j$-colorable subgraph
covers at most $\alpha_j(G)$ vertices. Summing the requirements
over all vertices gives $\chi_{f,j}(G)\ge |V(G)|/\alpha_j(G)$.
If $G$ is vertex-transitive, each vertex belongs to the same
number $r$ of induced $j$-colorable subgraphs of maximum order.
Giving each of these subgraphs weight $1/r$ gives equality.
In particular,
\[
 \chi_{f,j}(K(n,k))=\frac{\binom nk}{\alpha_j(K(n,k))}.
\]
Thus a construction giving a lower bound on $\alpha_j(K(n,k))$
gives an upper bound on $\chi_{f,j}(K(n,k))$. As in Katona's
proof, a smaller subgraph may suffice to establish the matching
lower bound on $\chi_{f,j}(K(n,k))$.

We first give a sufficient condition for the deletion of any
vertex of a vertex-transitive graph $G$ to decrease $\chi_{f,j}(G)$.

\begin{lemma}\label{lem:fb-span}
Let $j$ be a positive integer and let $G$ be a
vertex-transitive graph with at least two vertices.
Let $\mathcal B$ be the collection of all maximum $j$-colorable
subsets of $V(G)$. If the vectors $\ind_B$ for $B\in\mathcal B$
span $\mathbb R^{V(G)}$, then for every vertex $v$ of $G$,
$\chi_{f,j}(G-v)<\chi_{f,j}(G)$.
\end{lemma}
\begin{proof}
Let $N=|V(G)|$ and $M=\alpha_j(G)$. As above, each
vertex belongs to the same number $r$ of members of $\mathcal B$.
Giving each $G[B]$ with $B\in\mathcal B$ weight $1/r$ covers
each vertex with weight one and gives total weight
$N/M=\chi_{f,j}(G)$.

We fix a vertex $v$. By hypothesis, there are real numbers
$c_B$, one for each $B\in\mathcal B$, such that
\[
  \sum\limits_{B\in\mathcal B}c_B\ind_B=\ind_{\{v\}}.
\]
Summing the coordinates gives $\sum\limits_{B\in\mathcal B}c_B=1/M$.
For sufficiently small $\varepsilon>0$, we give $G[B-\{v\}]$ weight
$1/r-\varepsilon c_B$, adding the weights if the same set occurs
more than once. All weights are nonnegative, every vertex of
$G-v$ is still covered with weight one, and the total weight
is $(N-\varepsilon)/M<N/M$.
\end{proof}

\subsection{$\chi_{f,2}(O_k-v)<\chi_{f,2}(O_k)$}

For $j=2$ we use the freedom in the choice of $\Sel$
in Theorem~\ref{selectors} to verify the hypothesis of
Lemma~\ref{lem:fb-span} for $O_k$.
\begin{lemma}\label{lem:odd-span}
For every $k\ge1$, the characteristic vectors of the maximum
$2$-colorable families in $O_k$ span $\mathbb R^{V(O_k)}$.
\end{lemma}
\begin{proof}
Let $\mathcal B$ be the collection of all maximum $2$-colorable
families in $O_k$ and let $L$ be the span of their characteristic
vectors. For disjoint
$X,Y\subseteq[2k+1]$, let $\mathcal F(X,Y)$ consist of the
$k$-sets containing $X$ and avoiding $Y$, and let $u(X,Y)$
be its characteristic vector. Let $a=\lfloor(k-1)/2\rfloor$
and $m=k-a$. We claim that for $|X|,|Y|\le m$,
\[
 \frac{u(X,Y)}{|\mathcal F(X,Y)|}
 -\frac{u(Y,X)}{|\mathcal F(Y,X)|}\in L.
\]
When $|X|=|Y|=m$, we use item~1 of Theorem~\ref{selectors}
with equal weights, $b=m-1$ and $B'=X\cup Y$. Replacing $X$
by $Y$ in a selection containing $X$ replaces $\mathcal F(X,Y)$
by $\mathcal F(Y,X)$ in a maximum $2$-colorable family. Thus
$u(X,Y)-u(Y,X)\in L$, and the two families have the same size.
For smaller sets we average the normalized differences over
all disjoint $m$-sets extending $X$ and $Y$, respectively.
By symmetry the first vectors average to the uniform weight
on $\mathcal F(X,Y)$ and the second to the uniform weight
on $\mathcal F(Y,X)$. This proves the claim.

We prove by induction on $|T|$ that $u(T,\varnothing)\in L$
for every $T$ of size at most $k$. For $T=\varnothing$ this
follows since, by vertex transitivity, the sum of the vectors
$\ind_B$ is a positive multiple of the all-ones vector.
For $1\le |T|\le k$, since $k<2m$, we can partition $T$ into
$X,Y$ with $|Y|<|X|\le m$. By inclusion-exclusion,
\[
 u(X,Y)=\sum\limits_{J\subseteq Y}(-1)^{|J|}u(X\cup J,\varnothing).
\]
By induction, only the term $(-1)^{|Y|}u(T,\varnothing)$
may lie outside $L$. For $u(Y,X)$ the corresponding term is
$(-1)^{|X|}u(T,\varnothing)$. Since
$|\mathcal F(X,Y)|/|\mathcal F(Y,X)|=(k+1-|X|)/(k+1-|Y|)<1$,
these terms cannot cancel in the normalized difference above.
Thus $u(T,\varnothing)\in L$. For $|T|=k$ these are precisely
the standard basis vectors.
\end{proof}

Since $O_k$ is vertex-transitive, Lemmas~\ref{lem:fb-span}
and~\ref{lem:odd-span} give $\chi_{f,2}(O_k-v)<\chi_{f,2}(O_k)$
for every $k\ge1$ and every vertex $v$ of $O_k$.

\newpage
\section{Remarks and future work}\label{future-work}

For a strict weighted majority $\mathcal M$, let its
\emph{minimum support size} be the least number of positive
coordinates of a weight vector $w$ for which $\Maj(w)=\mathcal M$.
In all our examples, the first $j-1$ families in
Conjecture~\ref{structure} can be chosen to have odd minimum
support size. In fact, they can be chosen to be majorities on
pairwise disjoint odd sets.

Indeed, let $A\subseteq[n]$ have size $2a+1$, where $0\le a<k$.
For any $x\in A$ and $y\notin A$, there is a $k$-set containing
$x$ and avoiding $y$ with exactly $a+1$ points in $A$.
Replacing $x$ by $y$ takes this set outside the majority on $A$.
Thus every weight vector defining this same family satisfies
$w_x>w_y\ge0$. Since $\ind_A$ defines the family, its minimum
support size is $2a+1$.

We leave open whether these two properties hold in general,
as we have not yet tested them on enough examples to propose
them as conjectures.

In what follows, we state some further results in
support of our conjectures, together with a few related results.
We first present those for which we have theoretical proofs and
then those whose proofs require some computation. The proofs
will be presented in forthcoming work in collaboration with
other colleagues.

\subsection{Theoretically proved results}\label{sec:theoretical}

\paragraph{A linear algebra proof for odd graphs.}
The spanning condition in Lemma~\ref{lem:fb-span}
also leads to a linear algebra proof of the main results
on odd graphs. For this proof we associate
a vector with each balanced path. By computing the rank of
the matrix of these vectors and bounding the rank of certain
subsets of its rows, we obtain the inequality in
Lemma~\ref{fold-count} together with its equality cases.
The rest of the proof of Theorem~\ref{odd-main},
Corollary~\ref{weighted-odd} and Theorem~\ref{selectors}
then proceeds as in Sections~\ref{sec-comparison}
and~\ref{odd-equality}.

A related linear algebra argument gives the following
strengthening of Theorem~\ref{odd-main}. If we color each
vertex of $O_k$ red or blue, without requiring the coloring
to be proper, then there are at least $B_2(k)$ pairwise
vertex-disjoint monochromatic edges. More generally, if $z$
vertices are left uncolored, there are at least
$\max\{0,B_2(k)-z\}$ such edges. Both bounds are sharp.
\paragraph{Unions of stars.}
For $n-j\ge20k$, every maximum $j$-colorable family in $K(n,k)$
is the union of $j$ stars with distinct centers. For sufficiently
large $k$, the same conclusion holds for $n-j\ge10k/3$,
independently of $j$. Thus Conjectures~\ref{size}
and~\ref{structure} hold in these ranges.

\paragraph{When two stars are optimal.}
For $k\ge2$, let $r(k)$ be the least integer such that, for every
$n\ge r(k)$, the union of two stars with distinct centers is a
maximum $2$-colorable family in $K(n,k)$. Let $n=2k+s$.
For all sufficiently large $k$, two stars are optimal
if $s\ge2.141\sqrt{k}$, whereas for $1\le s\le0.5154\sqrt{k}$
the construction preceding Conjecture~\ref{two-conj} covers more
vertices than two stars. Thus $r(k)-2k$ is of order $\sqrt{k}$.

\paragraph{When one color class is a majority on an odd set.}
Let $n=2k+s$ with $s\ge2$. For a fixed integer $a$ with
$0\le a<k$, let $A$ be a $(2a+1)$-subset of $[n]$.
Suppose that the first color class consists of all $k$-sets
containing at least $a+1$ points of $A$. The two color
classes together cover at most $\binom nk-H_a(k,s)$ vertices.
Equality holds if and only if there is a point $y\in[n]-A$
such that the second color class consists of all $k$-sets $S$
outside the first color class for which either $y\in S$ or
$|S\cap([n]-A)|\ge k-a+s$.

Thus, for $w=\ind_{[n]-A}+s\ind_{\{y\}}$, the second color
class at equality is precisely $\Maj(w)-\Maj(\ind_A)$.
Allowing $a$ and $A$ to vary, we obtain the value in
Conjecture~\ref{two-conj} for the maximum number of vertices
covered under the restriction that one color class is a
majority on an odd set.

\paragraph{$\alpha_2(K(2k+2,k))$.}
For $s=2$, the unique value of $a$ minimizing
$H_a(k,2)$ is $0$ for $k\le9$ and $\lfloor k/2\rfloor-1$
for $k\ge10$. Together with the computations in
Section~\ref{sec:computational}, the following results verify
Conjecture~\ref{two-conj} for $s=2$ and $k\le12$.

For $1\le k\le4$ we have
$\alpha_2(K(2k+2,k))=\binom{2k+2}k-\binom{2k}k$.
For $k\le3$ this follows from the result of Frankl and
F\"uredi~\cite{FF}. For $k=4$, a separate argument using the
Kruskal--Katona theorem gives $\alpha_2(K(10,4))=140$.
For $k\ge10$, the construction with $a=\lfloor k/2\rfloor-1$
covers more vertices than two stars.

As $k$ tends to infinity, the proportion of vertices we must
delete to make $K(2k+2,k)$ bipartite is asymptotic to
$2/\sqrt{\pi k}$. More generally, if $s$ is a positive integer
that may depend on $k$ and $s=o(\sqrt{k})$, then
\[
 \frac{D_2(2k+s,k)}{\binom{2k+s}k}
       =(1+o(1))\frac{s}{\sqrt{\pi k}}.
\]

\paragraph{$\alpha_{n-2k+1}(K(n,k))$.}
Let $k\ge2$, $n\ge2k$ and $j=n-2k+1$.
For $n=2k+1$ we have $j=2$. In this case Theorem~\ref{selectors}
also allows us to count the maximum $2$-colorable families in
$O_k$ that are unions of two strict weighted majorities.
As $k$ tends to infinity, their proportion among all maximum
$2$-colorable families in $O_k$ tends to zero. Thus almost all
these families require ties in Conjecture~\ref{structure}.

For general $n$ and $k$, we bound the number of vertices that
must be deleted to reduce the chromatic number by one. We obtain
\[
 D_j(n,k)\ge
 \max\left\{\frac{2}{k+1}\left(\frac{25}{9}\right)^{5(k-1)/6},
             4^{k-1}e^{-0.215j}\binom nj^{-10/13}\right\}.
\]
The first bound, with exponential base
$(25/9)^{5/6}=2.342868\ldots$, answers the question of Kiselev
and Kupavskii~\cite{KK} without the use of a computer.
The second is useful when $j$ is small compared with $k$.

More generally, for $n\ge2k$ and any positive integer
$j$, we have $D_{j+1}(n+1,k)\le D_j(n,k)$. Indeed, when we add
a point to the ground set, we can use the star centered at this
point as an additional color class. Thus, for fixed $k$ and
fixed $n-j$, the number $D_j(n,k)$ is nonincreasing as $n$
increases and is therefore eventually constant.

For $j=n-2k+1$, our conjecture is that $D_j(n,k)$ is constant
and equal to $3^{k-1}$ for all $n\ge3k-2$. While this is a
challenging conjecture, we have explicit values of $n_0(k)$ for
which $D_j(n,k)$ is constant for all $n\ge n_0(k)$. For $k=2,3$,
this allows us to verify the conjecture theoretically. For $k=4$,
the conjecture is verified with the aid of finite computations,
as reported in Section~\ref{sec:computational}.

\paragraph{$\alpha_{n-2k}(K(n,k))$.}
For $k=2$ and $k=3$, the union of $n-2k$ stars with distinct
centers is optimal for every $n\ge2k+1$. Thus
$D_{n-4}(n,2)=6$ for $n\ge5$ and $D_{n-6}(n,3)=20$ for $n\ge7$.
For arbitrary $k\ge2$, the case $n=2k+1$ follows from the
Erd\H{o}s--Ko--Rado theorem.

For $k\ge2$ and $j=n-2k\ge3$, we restrict attention to partial $j$-colorings
of $K(n,k)$ for which there are sets $A_1,\ldots,A_j\subseteq[n]$
such that $\sum\limits_{i=1}^j|A_i|\le n$ and any two members of
the $i$th color class have a common point in $A_i$ for each $i$.
Among these colorings the minimum number of vertices outside
the $j$ color classes is
$\min\{\binom{2k}k,B_j(k+1)\}$. Thus under this restriction
one of the two constructions in Section~\ref{sec-conjectures}
is optimal, even when the sets $A_i$ overlap.

\paragraph{Connectivity of the complexes associated with $K(n,k)$ after vertex deletions.}
Let $k\ge3$ and $n\ge2k+1$. If we delete at most $2k-1$
vertices from $K(n,k)$, then for the remaining graph $G$,
the neighborhood complex, the Lov\'asz complex, the box complex
$B(G)$ and $\operatorname{Hom}(K_2,G)$ are all
$(n-2k-1)$-connected. The box complex $B_0(G)$, in which
one side of a complete bipartite graph may be empty, is
$(n-2k)$-connected. Consequently $\chi(G)=n-2k+2$.
For each of these complexes the bound is sharp. There is a
choice of $2k$ vertices whose deletion lowers the connectivity
of the complex while leaving the chromatic number unchanged.

\paragraph{Fractional covers after vertex deletion.}
Let $k\ge1$, $j\ge2$, $n=2k+j-1$ and $G=K(n,k)$.
The result of Section~\ref{sec:smallest-fb} for odd graphs extends
to $G$ under the numerical assertion of Conjecture~\ref{drop-conj}.
If $\alpha_j(G)=\binom nk-B_j(k)$, then
$\chi_{f,j}(G-v)<\chi_{f,j}(G)$ for every vertex $v$ of $G$.

\paragraph{$\chi_{f,j}(K(n,k))$ and Steiner designs.}

For $2\le j\le k$, a Steiner $j$-$(n,k,1)$ design is a family
of $k$-subsets of $[n]$, called blocks, such that every $j$-subset
of $[n]$ is contained in exactly one block.

Suppose that either $\frac{n-1}{k-1}\ge k^2-k+j$ or both
$j\ge3$ and $n\ge4k^2$. Every induced subgraph $H$ of
$K(n,k)$ satisfying $\chi_{f,j}(H)=\chi_{f,j}(K(n,k))$
has at least $\binom nj/\binom kj$ vertices. Equality
holds if and only if $V(H)$ is the family of blocks of a
Steiner $j$-$(n,k,1)$ design.

For $j=2$ we have a criterion valid for all $k\ge3$ and $n\ge2k$. Let $\mathcal D$ be the family of blocks
of a Steiner $2$-$(n,k,1)$ design. Then
$\chi_{f,2}(K(n,k)[\mathcal D])=\chi_{f,2}(K(n,k))$
if and only if every maximum intersecting subfamily of
$\mathcal D$ consists of all the blocks through a point.
In this case no induced subgraph with fewer than
$\binom n2/\binom k2$ vertices has the same value.

\subsection{Computational results}\label{sec:computational}

\paragraph{$\alpha_{n-2k+1}(K(n,k))$.}
For $k=4$ we use finite computations to obtain the value predicted by
Conjecture~\ref{drop-conj}. More precisely, for $n\ge8$ we have
$\alpha_{n-7}(K(n,4))=\binom n4-B_{n-7}(4)$.
Thus for $2\le k\le4$ and $j=n-2k+1\ge2$, deleting
any vertex of $K(n,k)$ strictly decreases $\chi_{f,j}(K(n,k))$.

For $k\ge2$ and $n\ge2k$, a computer-assisted proof
increases the exponential base from $2.342868\ldots$ to $2.66285$
and gives
\[
 D_{n-2k+1}(n,k)\ge\frac{(2.66285)^{k-1}}{k}.
\]
For $k\ge4270$ and $2k\le n\le7k/3$, we obtain
$D_{n-2k+1}(n,k)\ge3^{k-1}$. For $k=5$ the first case
beyond the odd graph is $K(12,5)$. Here we obtain
$75\le D_3(12,5)\le90$, and Conjecture~\ref{drop-conj}
predicts equality in the upper bound.

For $k=5$, if the deleted sets are pairwise
intersecting, at least $81$ deletions are necessary. For $k=6$,
if all the deleted sets contain a common point, at least $243$
deletions are necessary. In each case the construction
with a spare point preceding Conjecture~\ref{drop-conj} attains
the bound for every $n\ge3k-2$.

\paragraph{$\alpha_2(K(2k+2,k))$.}
For $5\le k\le12$, our computations give the following values.
\[
\setlength{\arraycolsep}{5pt}
\renewcommand{\arraystretch}{1.12}
\begin{array}{c|rrrrrrrr}
 k &5&6&7&8&9&10&11&12\\ \hline
 \alpha_2(K(2k+2,k))&540&2079&8008&30\,888&119\,340&
 463\,694&1\,811\,460&7\,081\,126
\end{array}
\]
Together with the results of Section~\ref{sec:theoretical},
this shows that in $K(2k+2,k)$ the union of two stars with
distinct centers is optimal if and only if $k\le9$.
For $k=10,11,12$, the construction preceding
Conjecture~\ref{two-conj} attains the maximum with $a=4,4,5$,
respectively. In each of these three cases the maximum
$2$-colorable family is unique up to a permutation of the
ground set.

\subsection{What remains open}

Conjectures~\ref{size} and~\ref{structure} remain open in general.
For two colors, Conjecture~\ref{two-conj} would follow if we could
always choose a maximum $2$-colorable family with a coloring in
which one color class consists of all $k$-sets containing more
than half the points of some odd set $A$. Even for $n=2k+2$,
we do not know whether this holds for every $k$.

The exact threshold $r(k)$ is also unknown. If
Conjecture~\ref{two-conj} holds, the comparison of the values
$H_a(k,s)$ predicts that $(r(k)-2k)/\sqrt{k}$ tends to a
constant approximately equal to $0.515415$.

For $j=n-2k+1$, Conjecture~\ref{drop-conj} predicts both the
value of $D_j(n,k)$ and all minimum deletion families.
In particular, for $n\ge3k-2$ the predicted value is $3^{k-1}$.
The exact value in this range remains open in general.

For $k\ge4$ and $j=n-2k\ge3$, we do not know in general whether
$D_j(n,k)=\min\{\binom{2k}k,\allowbreak B_j(k+1)\}$ when we impose no
restriction on the color classes.

\subsection*{Acknowledgments}

We thank Weihua He for his warm hospitality during our visit to
Guangdong University of Technology, where we completed this work.
His research is supported by the National Natural Science Foundation
of China (NSFC) under Grant No.~12426663.

Reza Naserasr received support from the ``Emergence'' program
(ANR-18-IdEx-0001), part of the French government's
``Investissement d'Avenir'' initiative administered by the
Agence nationale de la recherche (ANR).
Lujia Wang is partially supported by NSFC Grant No.~12371359.
The funding agencies had no role in the research, the preparation
of the manuscript, or the decision to submit it for publication.

\clearpage
\subsection*{Glossary of notation}\label{notation}
\begingroup
\fontsize{9}{10.3}\selectfont
\setlength{\tabcolsep}{5pt}
\renewcommand{\arraystretch}{1.02}
\newsavebox{\KneserGlossary}
\begin{lrbox}{\KneserGlossary}
\begin{tabular}{p{.245\linewidth}p{\dimexpr.755\linewidth-4\tabcolsep\relax}}
\hline
\textbf{Notation or term} & \textbf{Meaning}\\ \hline

\multicolumn{2}{l}{\bfseries Families and weights}\\* \hline
$[n],\ \binom Xk$&\rule[-5.5pt]{0pt}{15.5pt}The set $\{1,\ldots,n\}$ and the family of $k$-subsets of $X$.\\ \hline
$K(n,k)$&\rule[-5.5pt]{0pt}{15.5pt}The graph on $\binom{[n]}k$ with disjointness as adjacency.\\ \hline
$O_k$&The odd graph $K(2k+1,k)$.\\ \hline
$\alpha_j(G)$&Maximum order of a $j$-colorable induced subgraph of $G$.\\ \hline
$\chi_{f,j}(G)$&Minimum total weight of a fractional cover of $V(G)$ by induced $j$-colorable subgraphs.\\ \hline
$D_j(n,k)$&\rule[-5.5pt]{0pt}{15.5pt}Minimum number left uncolored, $\binom nk-\alpha_j(K(n,k))$.\\ \hline
$\ind_S,\ w(S)$&The indicator of $S$ and its weight $\langle w,\ind_S\rangle$.\\ \hline
$\Maj(w)$&\rule[-5.5pt]{0pt}{15.5pt}The $k$-sets $S$ with $w(S)>\tfrac12 w([n])$.\\ \hline
$\mathcal T(w)$&\rule[-5.5pt]{0pt}{15.5pt}The $k$-sets $S$ with $w(S)=\tfrac12 w([n])$.\\ \hline
$\mathcal H$&An intersecting family of $k$-sets of weight at least $1/2$ under $w^{(j)}$ in Conjecture~\ref{structure}.\\ \hline
\multicolumn{2}{l}{\bfseries Blocks and selections}\\* \hline
$A_i,\ A_j'$&Block of size $2a_i+1$ and the enlarged last block.\\ \hline
Balanced tuple&Nonnegative integers $a_1,\ldots,a_j$ differing by at most one.\\ \hline
$h(t)$&\rule[-5.5pt]{0pt}{15.5pt}The number $\binom{2t+1}{t}$ of $t$-subsets of a $(2t+1)$-set.\\ \hline
$B_j(k)$&Minimum of $\prod\limits_{i=1}^j h(a_i)$ over $a_i\ge0$ with $\sum\limits_i a_i=k-1$.\\ \hline
$H_a(k,s)$&\rule[-5.5pt]{0pt}{15.5pt}\(\displaystyle \bigl|\bigl\{S\in\tbinom{[2k+s-1]}{k}: a-s<|S\cap[2a+1]|\le a\bigr\}\bigr|\)\\ \hline
Selection $\Sel$ on $X$&For $|X|=2m$, a family containing exactly one member of each complementary pair of $m$-subsets of $X$.\\ \hline
\multicolumn{2}{l}{\bfseries Partial two-colorings of the odd graph}\\* \hline
$\Rfam,\ \Bfam$&The red and blue color classes, respectively.\\ \hline
$\lambda,\ \mu$&Weights of a red vertex and a blue vertex, respectively.\\ \hline
$A,\ B,\ z$&Blocks of sizes $2a+1,2b+1$ and the remaining point $z$.\\ \hline
$B'$&The even block $B\cup\{z\}$.\\ \hline
$M_a$&$\big|\Maj(\ind_A)\big|$, where $|A|=2a+1$.\\ \hline
Simultaneous shift&The red family shifts left and the blue family shifts right.\\ \hline
\multicolumn{2}{l}{\bfseries Lattice paths and Dyck paths}\\* \hline
$\up,\ \ddn$&An up-step $(1,1)$ and a down-step $(1,-1)$.\\ \hline
Path&\rule[-5.5pt]{0pt}{15.5pt}Encoding of $S\in\binom{[n]}k$ on the integer grid $[0,n]\times[k-n,k]$.\\ \hline
$P_{n,S},\ P_S$&Path of length $n$ with up-steps precisely at positions in $S$.\\ \hline
$H_P(i)$&Height of $P$ after $i$ steps.\\ \hline
$H_S(i)$&Height of $P_S$ at time $i$, equal to $2|S\cap[i]|-i$.\\ \hline
$Q$ weakly above $P$&The inequality $H_Q(i)\ge H_P(i)$ holds at every time $i$.\\ \hline
Balanced path&A path that ends at the same height at which it starts.\\ \hline
$\mathcal B_t$&Balanced paths from $(0,0)$ to $(2t,0)$.\\ \hline
$\Dy_t$&Dyck paths of length $2t$, namely the paths in $\mathcal B_t$ that never go below height $0$.\\ \hline
$\mathrm{Cat}_t$&\rule[-5.5pt]{0pt}{15.5pt}The Catalan number $|\Dy_t|=\binom{2t}{t}/(t+1)$.\\ \hline
Excursion&Part of a balanced path between successive visits to height zero.\\ \hline
$-P$&Reflection of $P$ in the horizontal axis.\\ \hline
$|P|$&Dyck path obtained by reflecting the parts of $P$ below the axis.\\ \hline
$|\mathcal U|$&Number of paths in the family $\mathcal U$.\\ \hline
Marked Dyck path&A Dyck path with either its origin or one up-step marked.\\ \hline
$d$&Depth of the balanced path $P$ below the horizontal axis, $-\min_i H_P(i)$.\\ \hline
\multicolumn{2}{l}{\bfseries Comparison of the two color classes}\\* \hline
Distinguished step&Last step from $0$ to $-1$ for red, first such step for blue.\\ \hline
$p,\ q$&The distinguished step is at position $2p+1$ and $q=k-p$.\\ \hline
$r_p,\ b_p$&Red and blue path counts for position $2p+1$.\\ \hline
Comparison path at $p$&A path $U\,\ddn\,(-V)$ with $U\in\Dy_p$ and $V\in\Dy_q$.\\ \hline
Comparison array at $p$&The $\mathrm{Cat}_p\times \mathrm{Cat}_q$ table with entry $U\,\ddn\,(-V)$ in row $U$, column $V$.\\ \hline
$R,\ B$&Numbers of red and blue entries in the comparison array.\\ \hline
$\mathcal U_V$&The set of $U\in\Dy_p$ for which $U\,\ddn\,(-V)$ is red.\\ \hline
$r(V)$&Number of red paths $P\,\ddn\,(-V)$ with $P\in\mathcal B_p$.\\ \hline
$t$ in Section~\ref{odd-equality}&First red position, with $a=t-1$ and $b=k-t$.\\ \hline
$L,\ J$&The intervals $[2t]$ and $\{2t,\ldots,2k+1\}$.\\ \hline
$W+x$&The set $W\cup\{x\}$.\\ \hline
Choice at $W$&Which of $W+x,W+y$ had the given color before the shift.\\ \hline
\end{tabular}
\end{lrbox}
\noindent\makebox[\linewidth][c]{%
  \ifdim\dimexpr\ht\KneserGlossary+\dp\KneserGlossary\relax>.935\textheight
    \resizebox*{!}{.935\textheight}{\usebox{\KneserGlossary}}%
  \else
    \usebox{\KneserGlossary}%
  \fi}%
\par\endgroup
\clearpage

\subsection*{Declaration of generative AI and AI-assisted technologies}

Our main conjectures predate the AI era. Advances in AI
have since helped us obtain substantial evidence in support of
these conjectures, much of which we report in
Section~\ref{future-work}.

The ideas behind Lemma~\ref{lem:fb-span} first led us to a proof
of our main results using linear algebra. We later developed the
combinatorial proof for odd graphs presented in
Sections~\ref{sec-comparison} and~\ref{odd-equality}. We used AI
in developing both proofs.

We wrote the manuscript and used AI to help organize the arguments
and revise the exposition. We have reviewed the material developed
with AI assistance and take full responsibility for the contents
of the paper.

\end{document}